\documentclass{amsart}
\usepackage[utf8]{inputenc}
\usepackage{array}
\usepackage{tabularx}
\usepackage{enumerate}
\usepackage{placeins}
\usepackage{amssymb}
\usepackage{transparent}
\usepackage[pdftex]{graphicx}
\usepackage{tikz}
\usetikzlibrary{knots}
\usepackage{comment}
\usepackage{tikz-cd}
\usetikzlibrary{graphs}
\usepackage{comment}
\usepackage{blindtext}
\usepackage{hyperref}\hypersetup{colorlinks,allcolors=black}
\usepackage{varwidth}
\usepackage{import}
\usepackage{float}
\usepackage{amsmath}
\usepackage{amsthm}
\usepackage{calc}
 
\usepackage{caption}
\usepackage{subcaption}
\usepackage{wrapfig}
\usepackage[all]{xy}

\newcommand{\handle}[1]{$#1$\text{-handle}}
\newcommand{\handles}[1]{$#1$\text{-handles}}

\newcommand{\OB}{\operatorname{OB}}
\newcommand{\remove}[1]{\setminus\operatorname{int}{\nu}#1}

\newcommand{\R}{\mathbb{R}}
\newcommand{\Z}{\mathbb{Z}}

\makeatletter
\newtheorem*{rep@lemma}{\rep@title}
\newcommand{\newreplemma}[2]{%
\newenvironment{rep#1}[1]{%
 \def\rep@title{#2 \ref{##1}}%
 \begin{rep@lemma}}%
 {\end{rep@lemma}}}
\makeatother

\makeatletter
\newtheorem*{rep@corollary}{\rep@title}
\newcommand{\newrepcorollary}[2]{%
\newenvironment{rep#1}[1]{%
 \def\rep@title{#2 \ref{##1}}%
 \begin{rep@corollary}}%
 {\end{rep@corollary}}}
\makeatother

\makeatletter
\newtheorem*{rep@theorem}{\rep@title}
\newcommand{\newreptheorem}[2]{%
\newenvironment{rep#1}[1]{%
 \def\rep@title{#2 \ref{##1}}%
 \begin{rep@theorem}}%
 {\end{rep@theorem}}}
\makeatother

\newtheorem{theorem}{Theorem}[section]

\newtheorem{lemma}[theorem]{Lemma}
\newtheorem{corollary}[theorem]{Corollary}
\newtheorem{proposition}[theorem]{Proposition}
\newtheorem*{proposition*}{Proposition}

\theoremstyle{definition}
\newtheorem{definition}[theorem]{Definition}
\newtheorem{remark}[theorem]{Remark}

\newtheorem{example}[theorem]{Example}
\newtheorem{algorithm}[theorem]{Algorithm}
\newreptheorem{theorem}{Theorem}
\newreplemma{lemma}{Lemma}
\newrepcorollary{corollary}{Corollary}
\newrepcorollary{algorithm}{Algorithm}

\definecolor{amaranth}{rgb}{0.9, 0.17, 0.31} 
\definecolor{carrotorange}{rgb}{0.93, 0.57, 0.13} 
\definecolor{citrine}{rgb}{0.89, 0.82, 0.04} 
\definecolor{dartmouthgreen}{rgb}{0.05, 0.5, 0.06} 
\definecolor{ballblue}{rgb}{0.13, 0.67, 0.8} 
\definecolor{ceruleanblue}{rgb}{0.16, 0.32, 0.75} 
\definecolor{amethyst}{rgb}{0.6, 0.4, 0.8} 
\definecolor{amber}{rgb}{1.0, 0.75, 0.0} 
\definecolor{burlywood}{rgb}{0.87, 0.72, 0.53} 

\title{Kirby diagrams of twist roll spun knot exteriors via open books}

\author{Chun-Sheng Hsueh}
\address{Department of Mathematics, National Taiwan University, Taipei 10617, Taiwan}
\email{chunshenghsueh@ntu.edu.tw}

\author{Felix Schm\"aschke}
\address{Humboldt-Universit\"at zu Berlin, Rudower Chaussee 25, 12489 Berlin, Germany.}
\email{schmascf@math.hu-berlin.de}

\begin{document}

\begin{abstract}
The exteriors of $2$-knots arising from spinning constructions, including twist, roll, and deform spinning, naturally carry the structure of an open book with boundary. We present an algorithm for constructing Kirby diagrams of $4$-dimensional open books with boundary. Moreover, given a knot diagram or a doubly pointed Heegaard diagram of a knot, we provide an algorithm to construct Kirby diagrams of the exterior of its twist roll spin. We obtain bounds on the number of handles in terms of the crossing number and the $1$-bridge genus of the underlying knot, independent of the twisting and rolling parameters.
\end{abstract}

\keywords{Doubly pointed Heegaard diagrams, Kirby diagrams, open books, open book embedding, twist roll spun knots, 2-knots, 4-manifolds} 

\makeatletter
\@namedef{subjclassname@2020}{%
  \textup{2020} Mathematics Subject Classification}
\makeatother

\subjclass[2020]{Primary: 57K45, Secondary: 57K40} 

\maketitle

\section{Introduction}
The goal is to better understand $2$-knots in the $4$-sphere via explicit descriptions of their exteriors. We construct Kirby diagrams of exteriors of twist roll spun knots~\cite{spinning, Fox, lit79, Zeeman} from a knot diagram or a doubly pointed Heegaard diagram. The complexity of a $2$-knot in $S^4$ obtained by spinning a classical knot in $S^3$ is naturally measured against the complexity of the underlying knot. We obtain bounds on the number of handles in the exterior of such $2$-knots in terms of the crossing number and the $1$-bridge genus of the underlying knot.

Every classical knot $K \subset S^3$ admits a \emph{$(g,1)$-decomposition} for some $g \geq 0$, also called a \emph{$1$-bridge decomposition}, which is a genus $g$ Heegaard splitting of the $3$-sphere $S^3 = W_1 \cup_\Sigma W_2$ such that $K \cap W_i$ is a single trivial arc in each handlebody $W_i$, $i=1,2$. The \emph{$1$-bridge genus} of $K$, denoted by $g_1(K)$, is the smallest integer $g \geq 0$ such that $K$ admits a $(g,1)$-decomposition. A genus $g$ doubly pointed Heegaard diagram combinatorially encodes a $(g,1)$-decomposition by marking on the Heegaard surface $\Sigma$ the pair of intersections with the knot; see Section~\ref{sec diagrams}.  We denote the \emph{handle count} of a Kirby diagram by the tuple $(n_1,n_2,n_3,n_4)$, where $n_k$ denotes the number of $k$-handles and $n_0=1$ unless otherwise stated.

\begin{theorem}\label{thm main}
    Let $K \subset S^3$ be a knot and $m,n \in \Z$. Then there is a Kirby diagram of the exterior of the $m$-twist $n$-roll spin of $K$ which is explicitly obtained from natural input data. More precisely,
    \begin{enumerate}[(i)]
        \item\label{input_knot_diagram} from a knot diagram of $K$ with $c>0$ crossings, Algorithms~\ref{alg:diagram} and~\ref{alg:nicemu} produce a Kirby diagram with handle count $(c,2c-2,c-1,0)$;
        \item\label{input_DPHD} from a genus $g$ doubly pointed Heegaard diagram of $K$, Algorithms~\ref{alg:g1decomposition} and~\ref{alg:nicemu} produce a Kirby diagram with handle count $(g+1,2g,g,0)$.
    \end{enumerate}
\end{theorem}

Applying (\ref{input_DPHD}) to a doubly pointed Heegaard diagram realizing minimal $1$-bridge genus generally yields a Kirby diagram with significantly fewer handles than applying (\ref{input_knot_diagram}) to a minimal crossing knot diagram. Consequently, the exterior of any twist roll spin of a $(1,1)$-knot, including torus knots and $2$-bridge knots, admits a handle decomposition with two \handles{1}, two \handles{2}, and one \handle{3}.

\begin{corollary}\label{cor:handle_count}
    Let $g_1=g_1(K)$ be the $1$-bridge genus of a knot $K$. Then there exists a Kirby diagram of the exterior of the $m$-twist $n$-roll spin of $K$ with handle count $(g_1+1,2g_1,g_1,0)$.
\end{corollary}

To construct Kirby diagrams of the exterior of twist roll spun knots, we provide Algorithm~\ref{alg:one}, which gives a Kirby diagram of a compact $4$-manifold $W$, possibly with nontrivial boundary, equipped with an open book structure; see Definition~\ref{def open book with boundary}. Algorithm~\ref{alg:nicemu} mentioned in Theorem~\ref{thm main} is a special case of Algorithm~\ref{alg:one}. 
To generalize the algorithm in~\cite{Hsueh_2024} for open books on a closed manifold and still be able to determine a manifold up to diffeomorphism, we include $3$-handles as part of the data of a Kirby diagram; see Section~\ref{sec diagrams}. Alternatively, Algorithm~\ref{alg:relative} constructs a relative Kirby diagram for open books with boundary, where the attaching information of $3$-handles becomes redundant.

The open book perspective accommodates twist spun and roll spun knots within a unified framework and extends to deform spun knots~\cite{lit79}, a broader class that contains twist roll spun knots. In Section~\ref{sec twist roll spun knots}, we place the spinning construction and its generalizations in the context of open book embeddings of $S^2$ in $S^4$, endowing the exterior of such $2$-knots with the structure of an open book with boundary; see Proposition~\ref{prop:open_book_w_boundary}. Among other examples in Section~\ref{sec examples}, we show the triviality of the $1$-twist spun trefoil using Kirby calculus, a special case of a result due to Zeeman~\cite{Zeeman}.

Recently, the authors of~\cite{triangulate} construct triangulations of the exterior of spun $2$-knots from a given triangulation of the underlying knot exterior and present an algorithm implemented in \emph{Regina}~\cite{regina}. Our Kirby diagram descriptions can be converted into triangulations using Burke's algorithm~\cite{Burke}.

Every $2$-knot in $S^4$ can be expressed as the union of two ribbon $2$-disks~\cite{KSS}. For an algorithm that takes as input ribbon presentations of a pair of ribbon $2$-disks with a common ribbon knot boundary and outputs a Kirby diagram for the exterior of the $2$-knot obtained by gluing the disks, see~\cite{GS_book, Nash_stipsicz}. Methods for constructing movie presentations of spun and twist spun knots can be found in~\cite{Fox_book} and~\cite{Montesinos}, respectively, and knotted surface diagrams for twist spun knots in~\cite{knotted_surface_diagram}. Other diagrammatic treatments of $2$-knots can be found, e.g.\ in~\cite{Kamada, GNS, banded_unlink_diagrams, Yoshikawa}.

\subsection*{Acknowledgment}
The authors would like to thank Marc Kegel for helpful discussions. Part of this paper has appeared in CSH's PhD thesis~\cite{Hsueh2026Braiding}. His PhD studies were supported by the Claussen-Simon-Stiftung and the Berlin Mathematics Research Center MATH+ (EXC-2046/2, project ID: 390685689), funded by the Deutsche Forschungsgemeinschaft (DFG) under Germany's Excellence Strategy. CSH is supported by Taiwan's NSTC Grant 115-2811-M-002-159.

\subsection*{AI declaration}
 GPT-6 was used only for proofreading earlier drafts of this paper.

\subsection*{Conventions}
Unless otherwise stated, manifolds are connected, compact, oriented, and smooth, and the maps between them are smooth. There is a preferred way to smooth corners~\cite[Remark~1.3.3]{GS_book}, hence we do not distinguish between manifolds with and without corners. We denote the manifold $W$ equipped with the opposite orientation by $\overline{W}$. For any $\ell$-knot $K \subset S^{\ell+2}$, we write $E(K) = S^{\ell+2} \remove{K}$ for the exterior, where $\ell=1,2$. Here, $\operatorname{int}(\nu K)$ denotes the interior of a tubular neighborhood $\nu K$ of $K$. The equivalence up to an orientation-preserving diffeomorphism of two manifolds is denoted by $\cong$.

\section{Handles, surgeries and their diagrams} 
\setcounter{subsection}{1}
\subsubsection{Handles, cores and cocores} We recall some background material (cf.\ ~\cite{GS_book}). An \emph{$n$-dimensional handle of index $k$}, or just \emph{\handle{k}}, is a copy of ${D^k \times D^{n-k}}$ attached to an $n$-dimensional manifold $W$ via an embedding
\[\phi \colon {\partial D^k \times D^{n-k}} \rightarrow \partial W\,.\]
The map $\phi$ is called the \emph{attaching map} and the images $\phi(\partial D^k \times 0)$, $0 \times \partial D^{n-k}$ and $\phi(\partial D^k \times D^{n-k})$ are called the \emph{attaching sphere}, \emph{belt sphere} and the \emph{attaching region}, respectively. Moreover, the subspaces $D^k\times 0$ and $0\times D^{n-k}$ are called \emph{core} and \emph{cocore}, respectively. The boundary of the manifold with the glued-in handle is obtained from the original boundary by replacing $\phi(\partial D^k \times D^{n-k})$ with $D^k \times \partial D^{n-k}$ using the gluing map $\phi$ restricted to $\partial D^k \times \partial D^{n-k}$. This procedure on the boundary is called \emph{surgery} along $\phi$, and the resulting manifold is uniquely defined up to diffeomorphism modulo the isotopy class of the attaching sphere $\phi(\partial D^k \times 0)$ and the choice of a trivialization of its tubular neighborhood called \emph{framing}.

\subsubsection{Handle decompositions} A \emph{handle decomposition of $W$} is an identification of a given $n$-manifold $W$ with a union of handles such that $W$ is obtained inductively by attaching handles starting with the $n$-dimensional disk $D^n$, a $0$-handle. More generally, a \emph{relative handle decomposition of $(W,M)$} is an identification of $W$ with $M\times [0,1]$ and a union of handles, which are inductively glued to $M \times [0,1]$ along $M \times 1$, for some $(n-1)$-manifold $M$ (potentially with nonempty boundary). Consequently, $M \cong M \times 0$ is part of the boundary of $W$, called the \emph{negative boundary} and denoted by $\partial_- W$. The exterior of $\partial_- W$ in the boundary of $W$ is called the \emph{positive boundary} and denoted by $\partial_+ W$.

\subsubsection{Diagrams}\label{sec diagrams}
Following~\cite[Proposition~4.2.13]{GS_book}, if $W$ is connected, it is always possible to rearrange the decomposition such that there is a unique $0$-handle. We fix an identification of the boundary of the unique $0$-handle with $S^{n-1}=\R^{n-1} \cup\{\infty\}$ and draw the attaching spheres of the handles together with framing data in $\R^{n-1}$. A presentation of a manifold in this way is called a \emph{diagram}. In~\cite{Cerf}
(cf.~\cite[Theorem~4.2.12]{GS_book}), it is shown that any two such diagrams represent diffeomorphic manifolds if they differ by a sequence of handle slides, isotopies, and creating/annihilating canceling handle pairs. A (relative) handle decomposition of $W$ also determines the (positive) boundary of $W$ via inductively performing surgery on the attaching sphere of each handle. If a manifold $M$ is presented as the (positive) boundary of $W$, which is given through a diagram, we say that $M$ is given by a \emph{surgery diagram}.  

To present a relative handle decomposition of $(W,M)$, we first assume that $M$ is presented as a surgery diagram and then superimpose the handles of $(W,M)$ on the surgery diagram of $M$. In other words, a diagram for a relative handle decomposition $(W,M)$ is a diagram of $W$ with two kinds of handles and it is understood that we first perform surgery along each of the handles of the first kind (cf.~\cite[Section~5.5]{GS_book}). By interpreting the surgery handles as ordinary handles, one obtains a diagram of the manifold obtained by gluing the corresponding filling of \(M\) to \(W\) along \(M\).

\begin{figure}[htbp]
    \centering
    \def\svgwidth{0.75\columnwidth}
	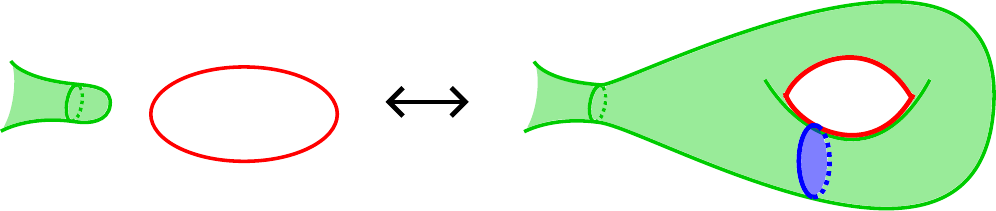
    \caption{Sliding a $3$-handle attaching sphere (in green) over a $2$-handle attaching circle (in red). Going from left to right we form a connected sum with the boundary torus of the tubular neighborhood of the attaching circle of the $2$-handle cut open along its framed longitude. The blue disk denotes where the visible part in $\R^3$ of the $3$-handle attaching sphere is cut open and capped during the reverse slide. }
    \label{fig:23handleslide}
\end{figure}

A \emph{Kirby diagram} is a diagram for $4$-manifolds. Here $2$-handles are given by a framed link~\cite{kirby_calculus}. Without going into more detail, such a framing is uniquely determined by a parallel curve or, in reference to a fixed framing by an integer (cf.~\cite[Section~4.5]{GS_book}). The attaching spheres of the $3$-handles are specified by embedded $2$-spheres in the boundary of the $2$-handlebody. In particular these $2$-spheres are allowed to pass over the $1$- and $2$-handles (see Section~\ref{sec submanifolds} for a precise definition) and are transported along Kirby moves. A pair of $2$- and $3$-handles forms a canceling pair if the attaching sphere of the $3$-handle transversely intersects the belt sphere of the $2$-handle in a single point (cf.~\cite{3handleattachments}). A further diagrammatic move, referred to as a $(3-2)$-handle slide in \cite{3handleattachments}, is obtained by forming the connected sum of the visible part of the attaching sphere of a $3$-handle with the boundary of a tubular neighborhood of the attaching circle of a $2$-handle, cut open along its framed longitude (see Figure~\ref{fig:23handleslide}). After surgery, the two newly introduced boundary components are capped off by parallel meridional disks of the surgery solid torus. Since these disks together with the intervening annulus bound a $3$-ball, the move corresponds to an isotopy of the attaching sphere in the boundary of the $2$-handlebody. The blue disk in Figure~\ref{fig:23handleslide} indicates the disk along which the inverse move is performed, thereby removing the additional annulus together with its two meridional caps.

In certain situations, it is not required to specify the attaching spheres of $3$- and $4$-handles to determine the resulting manifold up to diffeomorphism, such as when the manifold is closed~\cite{Laudenbach} (cf.~\cite[Section~4.4]{GS_book}) or simply-connected with connected boundary of a $2$-handlebody~\cite{three_handles}. As part of the output of Algorithm~\ref{alg:one}, we include the $3$-handle attaching spheres. In contrast, these are omitted in Algorithm~\ref{alg:relative} since the positive boundary is empty. 

For dimension $n=3$, there is a related concept.  A (relative) \emph{Heegaard splitting} $W=W_1 \cup_{\Sigma} W_2$, where $W_i$ is a \emph{handlebody} or \emph{compression body}, and $\Sigma = \partial_+ W_1 = \partial_- W_2$ the \emph{Heegaard surface}. The manifold $W$ is determined by its \emph{Heegaard diagram}, which is the triple $(\Sigma, \alpha, \beta)$, consisting of tuples $\alpha$ and $\beta$ each being a collection of simple pairwise disjoint curves determining the attaching spheres in $\Sigma$ of $2$-handles corresponding to $W_1$ and $W_2$, respectively.

A \emph{genus g doubly pointed Heegaard diagram} of a knot $K \subset S^3$ consists of a Heegaard diagram $(\Sigma_g,\alpha,\beta)$ together with two base points $$w,z\in \Sigma_g\setminus(\alpha\cup\beta)$$ such that $K$ is the union of $\gamma_1$ and $\gamma_2$, where $\gamma_1$ is an arc in $\Sigma\setminus\alpha$ connecting $w$ to $z$, slightly pushed into $W_1$ and $\gamma_2$ is an arc in $\Sigma\setminus\beta$ connecting $z$ to $w$, slightly pushed into $W_2$. More details can be found in the notes~\cite{Hom}.

\subsubsection{Submanifolds}\label{sec submanifolds} We say that a $d$-dimensional submanifold $V^d\subset W^n$ is \emph{compatible with a handle decomposition of $W$}, if the intersection with each handle of $W$ induces a handle decomposition of $V$. More precisely for every $k$-handle $D^k\times D^{n-k}$ there exists a disjoint union of parallel properly embedded disks
$
\bigsqcup_i D^{d-k}_i\subset D^{n-k}$ such that
\[
V\cap \varphi(\partial D^k\times D^{n-k})
=
\varphi(\partial D^k\times \bigsqcup_i D^{d-k}_i)\,,
\]
In particular, the intersection is empty whenever $d<k$. Let $h_0$ denote the $0$-handle of $W$. Thus, $V$ is obtained from $V_0=V\cap h_0$ by attaching
the handles $D^k\times D_i^{d-k}$, and can therefore
be specified by $V_0$ in the diagram of $W$.

Similarly, a $(d-1)$-dimensional submanifold $N^{d-1}\subset M^{n-1}$ is \emph{compatible with the surgery
diagram of $M=\partial W$} if it can be obtained as follows from
a possibly disconnected $(d-1)$-dimensional
submanifold $N_0\subset S^{n-1}$, possibly with
boundary such that for each attaching region $\phi(\partial D^k\times D^{n-k})$,
we require that
\begin{equation}\label{eq:N0bd}
    N_0\cap\phi(\partial D^k\times D^{n-k})
    =
    \phi(\partial D^k\times \Delta)\,,
\end{equation}
where $\Delta$ is a disjoint union of possibly empty collections  $D_i^{d-k}$ and $D_{+,j}^{d-k}$ which are pairwise disjoint
parallel disks and half-disks in $D^{n-k}$,
respectively. After the surgery construction, the space $N$ is uniquely obtained by replacing $\partial D^k \times D^{d-k}$ (resp.\ $\partial D^k\times D^{d-k}_+)$ with $D^k \times \partial D^{d-k}$ (resp.\ $D^k \times \partial_+D^{d-k}$, where $\partial_+ D^{d-k} = \partial D^{d-k} \cap D_+^{d-k}$). In the first case, we perform ordinary surgery along  $\varphi(\partial D^k \times D^{d-k})$, and in the second case, we attach a $k$-handle along $\varphi(\partial D^k \times \partial_+ D^{d-k})$. Therefore, to describe the submanifold $N$ we just indicate $N_0$ in our diagrams. Following~\cite{3handleattachments} we call $N_0$ the \emph{visible part} of $N$ and say that $N$ is \emph{represented by} $N_0$.

\section{Kirby diagrams of open books with boundary}
Recall that an \textit{abstract open book decomposition} of a closed $n$-manifold $X$ is a pair $(P,\varphi)$ consisting of a compact $(n-1)$-manifold $P$ with nonempty boundary and an orientation-preserving diffeomorphism $\varphi\colon P\rightarrow P$ that fixes a neighborhood of the boundary pointwise such that $P\times [0,1]/\sim$ is diffeomorphic to $X$, where $(x,1)\sim(\varphi(x),0)$ for every $x\in P$ and $(y,t)\sim(y,t')$ for every $t,t'\in [0,1]$ and $y\in\partial P$. The closed manifold $P\times [0,1]/\sim$ is called an \emph{open book} with \emph{page} $P$ and \emph{monodromy} $\varphi$.

On the constructive side, Kegel and the second-named author described an algorithm for constructing a trisection diagram of a $4$-dimensional open book~\cite{Kegel_2024}. Given a Heegaard diagram of the page, the first-named author provided an algorithm for constructing a Kirby diagram of an open book~\cite[Algorithm~4.4]{Hsueh_2024}.

In this section, we define open book decompositions of compact manifolds with nonempty boundary and generalize the aforementioned algorithm for constructing Kirby diagrams of open books.

\subsection{Open books with boundary and chapters}\label{sec obwb}
\begin{definition}\label{def open book with boundary}
    Let $n\geq2$ be a natural number. Given a connected, oriented, compact $(n-1)$-dimensional manifold $Q$ with nonempty boundary $\partial Q$ and an orientation-preserving diffeomorphism $\varphi\colon Q\rightarrow Q$, that pointwise fixes a compact, codimension-0 submanifold $\emptyset \neq B\subseteq \partial Q$, then $Q \times [0,1]/\sim$, where
    $$(x,1)\sim(\varphi(x),0) \text{ for every }x\in Q\text{, and}$$
    $$    (y,t)\sim(y,t')\text{ for every } t,t'\in [0,1]\text{, and }y\in B,$$
    is an \emph{abstract open book} with \emph{page} $Q$, \emph{monodromy} $\varphi$, and \emph{binding} $B$ and is also denoted by $\operatorname{OB}(Q,B,\varphi)$. Note that if $B \neq \partial Q$ we always assume that $P=\partial Q \setminus\mathrm{int} B$ is connected with non-empty boundary. 
\end{definition}

When the binding of an open book is given by $B=\partial Q$, then one obtains a closed manifold, which coincides with the standard concept of an abstract open book
$$\operatorname{OB}(Q,B,\varphi)=\operatorname{OB}(Q,\varphi).$$
In this situation, we omit the binding from the notation. 

\begin{figure}[htbp]
	\centering
	\def\svgwidth{0.2\columnwidth}
\begingroup%
  \makeatletter%
  \providecommand\color[2][]{%
    \errmessage{(Inkscape) Color is used for the text in Inkscape, but the package 'color.sty' is not loaded}%
    \renewcommand\color[2][]{}%
  }%
  \providecommand\transparent[1]{%
    \errmessage{(Inkscape) Transparency is used (non-zero) for the text in Inkscape, but the package 'transparent.sty' is not loaded}%
    \renewcommand\transparent[1]{}%
  }%
  \providecommand\rotatebox[2]{#2}%
  \newcommand*\fsize{\dimexpr\f@size pt\relax}%
  \newcommand*\lineheight[1]{\fontsize{\fsize}{#1\fsize}\selectfont}%
  \ifx\svgwidth\undefined%
    \setlength{\unitlength}{212.59840357bp}%
    \ifx\svgscale\undefined%
      \relax%
    \else%
      \setlength{\unitlength}{\unitlength * \real{\svgscale}}%
    \fi%
  \else%
    \setlength{\unitlength}{\svgwidth}%
  \fi%
  \global\let\svgwidth\undefined%
  \global\let\svgscale\undefined%
  \makeatother%
  \begin{picture}(1,1.15461509)%
    \lineheight{1}%
    \setlength\tabcolsep{0pt}%
    \put(0,0){\includegraphics[width=\unitlength,page=1]{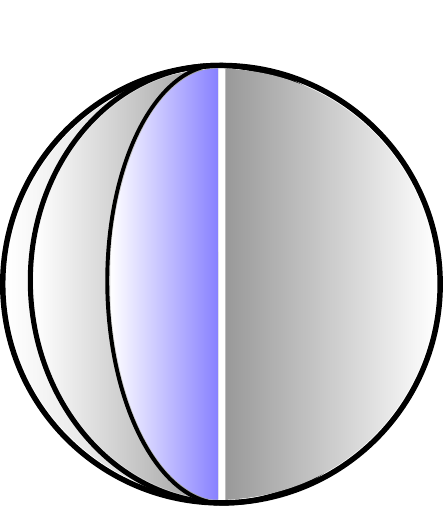}}%
    \put(0.45293796,1.06412402){\color[rgb]{1,0,0}\makebox(0,0)[lt]{\lineheight{1.25}\smash{\begin{tabular}[t]{l}$B$\end{tabular}}}}%
    \put(0.67405288,0.70257033){\color[rgb]{0,0,0}\makebox(0,0)[lt]{\lineheight{1.25}\smash{\begin{tabular}[t]{l}$\varphi$\end{tabular}}}}%
    \put(0,0){\includegraphics[width=\unitlength,page=2]{open_book.pdf}}%
    \put(0.29388216,0.50578656){\color[rgb]{0,0.09411765,1}\makebox(0,0)[lt]{\lineheight{1.25}\smash{\begin{tabular}[t]{l}$Q$\end{tabular}}}}%
    \put(0,0){\includegraphics[width=\unitlength,page=3]{open_book.pdf}}%
  \end{picture}%
\endgroup%

	\caption{$D^3$ as an open book with disk pages.}
    \label{fig:open_book}
\end{figure}

For example, when $B$ is given by an interval in the boundary of a disk as shown in Figure~\ref{fig:open_book}, then the open book $\operatorname{OB}(D^2,[0,1],\operatorname{id})$ is diffeomorphic to $D^3$. If $B=\partial D^2$, then the open book $\operatorname{OB}(D^2,\operatorname{id})$ is diffeomorphic to $S^3$. 

Let $W$ be an open book with boundary $\partial W$, page $Q\subset W$, binding $B$, and monodromy $\varphi\colon Q \to Q$. We denote by $P=\partial Q\setminus \mathrm{int}B $ the exterior of the binding. In fact, $P$ is the page of an open book on $\partial W$, since we have a canonical identification of $\partial W$ with $\OB(P,\varphi|_P)$, where the monodromy is given by restriction of $\varphi$ on $P$. 

For example, restricting to the boundary, Figure~\ref{fig:open_book} depicts an open book on $S^2$. The pages are $P= Q \cap \partial D^3 = \partial Q \cap \partial D^3$ and the binding is $B\cap\partial D^3=\partial B=\partial P$.

\begin{definition}
    Let $n\geq2$ be a natural number. Given a connected, oriented, compact $(n-1)$-dimensional manifold $Q$ with nonempty boundary $\partial Q$ and a compact, codimension-0 submanifold $B\subseteq \partial Q$, then $Q \times [0,1]/\sim'$, where
    $$(y,t)\sim'(y,t')\text{ for every } t,t'\in [0,1]\text{, and }y\in B,$$
    is called a \emph{chapter} with \emph{page} $Q$, \emph{binding} $B$ and is also abusively denoted by $Q\times [0,1]$.
\end{definition}

A chapter is a generalization of a \emph{half open book} introduced in~\cite{hsueh2025handledecompositionsstabilizationsopen, Hsueh_2024}. The fact that $Q \times [0,1]/\sim'$ and $Q \times [0,1]$ are diffeomorphic is explained in~\cite[Proposition~4.1.7]{Hsueh2026Braiding}.

An open book $W$ decomposes into two chapters
\begin{equation}\label{eq:W}
    W  = Q \times [0,1]  \cup_{\hat \varphi} \overline{Q \times [0,1]}\,,
\end{equation}
which are glued along the relative double given by
\begin{equation}\label{eq:D}
    Q \cup_{B} \overline{Q} := Q \times \{0\} \cup Q \times \{1\} \cup B \times [0,1] \subset \partial (Q \times [0,1])\,,
\end{equation}
with gluing map
\[
\hat \varphi= \mathrm{\varphi \cup id}\colon Q \cup_B \overline{Q} \to Q \cup_B \overline{Q}\,.
\]
The decomposition~\eqref{eq:W} induces a decomposition on the boundary
\begin{equation}\label{eq:pW}
    \partial W = P \times [0,1] \cup_{\hat \varphi_P} \overline{P \times [0,1]}\,,
\end{equation}
where the gluing map $\hat \varphi_P$ is given by restricting $\hat \varphi$ to the double $DP = P \cup_{\partial P} \overline{P} \subset Q \cup_B \overline{Q}$.

\begin{figure}[htbp]
	\centering
	\def\svgwidth{0,22\columnwidth}
	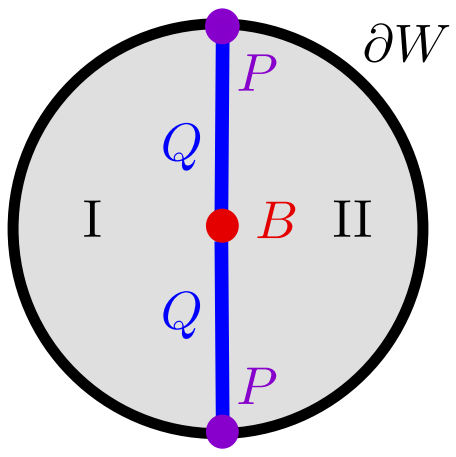
	\caption{A schematic of an open book $W$ as two chapters.}
    \label{fig:chapters}
\end{figure}

\subsection{Kirby diagram of $W$}\label{sec kd of W}
To obtain a Kirby diagram of an open book, we add to a handle decomposition of the first chapter handles induced by the upside-down handle decomposition~\cite[Figure~4.6]{GS_book} of the chapter. To begin with, we construct a handle decomposition on a chapter induced by a relative handle decomposition on the page.

From now on, let $W$ be a $4$-dimensional open book with boundary $\partial W$, page $Q$, binding $B$, and monodromy $\varphi$. The page of the open book induced on $\partial W$ is denoted by $P=Q\cap\partial W$. Let $I=[0,1]$ denote the unit interval, and let $\R_+ = [0,\infty)$ and $\R_-=(-\infty,0]$ denote the non-negative and non-positive real half-lines, respectively.

\begin{lemma}\label{lmm:decompose}
Given a relative handle decomposition $(Q,P)$ with $P \neq \emptyset$ given as a union of $1$- and $2$-handles only. Then after a suitable diffeomorphism of $\R^2$, the underlying handle decomposition of $Q$ has a diagram in $S^2=\R^2 \cup \{\infty\}$, where all attaching spheres of handles of $P$ are contained in $\R \times 0$ and attaching spheres of all other handles are contained in $\R \times \R_+$. Moreover, taking the product with $I$ of each handle gives a handle decomposition of $Q\times I$ whose surgery diagram in $S^3=\R^3 \cup \{\infty\}$ satisfies that the subspace
\begin{itemize}
    \item $\R \times \R_- \times \R$ represents the subspace $P \times I \subset \partial (Q \times I)$,
    \item $\R \times \R_+ \times \R$ represents the subspace  $Q\cup_B \overline{Q} \subset \partial (Q \times I)$ such that
    \item $\R \times \R_+ \times \R_-$ and $\R \times \R_+ \times \R_+$ represent the two copies of $Q$ in $Q \cup_B \overline{Q}$.
\end{itemize}
Additionally, under these identifications, a meridian associated to an attaching circle of a $2$-handle of $(Q,P)$ decomposes into two arcs, one in $\R \times \R_+ \times \R_-$ and one in $\R \times \R_+ \times \R_+$, each identified with the cocore of that $2$-handle in the corresponding copy of $Q$. 
\end{lemma}
\begin{proof}
    Given $P=h^2_0 \cup h^2_1$ and $Q=P\times I \cup h^3_1 \cup h^3_2$, where $h^d_i$ denotes the disjoint union of all $d$-dimensional $i$-handles. By definition the underlying decomposition is \[Q = h^2_0 \times I \cup h^2_1 \times I \cup h^3_1 \cup h^3_2 \,,\]
    where attaching spheres of $h^3_i$ are attached at $h^2_0 \times 1 \cup h^2_1\times 1$. We identify $S^2=\R^2 \cup\{\infty\}$ with the boundary of $h^2_0 \times I$ such that $\partial h^2_0 \times 1/2$ is $\R \times 0 \cup\{\infty\}$ and $h^2_0 \times 1$ is mapped to $\R \times \R_+$. Then by construction, the attaching spheres of $h^2_1$ are contained in $\R \times 0$ as required and other handles are in $\R \times \R_+$. Taking the product with $I$ of all handles of $Q$ amounts to a diagram of $Q \times I$ with all attaching spheres on $\R^2 \times 0 \subset S^3 =\R^3 \cup\{\infty\}$ and blackboard framing for all $2$-handles. 
    
    By construction, the subspace $\R \times \R_-$ represents $P \subset \partial Q$ and after taking the product with $I$ of all handles of $Q$ we conclude that $\R \times \R_- \times \R$ represents $P \times I \subset \partial (Q \times I)$. Hence (the closure of) its complement $Q \cup_B \overline{Q}$ is represented by $\R\times \R_+ \times \R$. Condition~\eqref{eq:N0bd} (in Section~\ref{sec submanifolds}) is met because of the blackboard framing. $\R \times \R_+\times \R_\pm$ represents subspaces with induced handle decomposition of $(Q,P)$, which gives $Q$ and for each $2$-handle with attaching sphere $\varphi(\partial D^2 \times 0)$ its cocore is given by the arc $\varphi(p \times \partial_+ D^2)$ for some $p\in \partial D^2$ as described.
\end{proof}

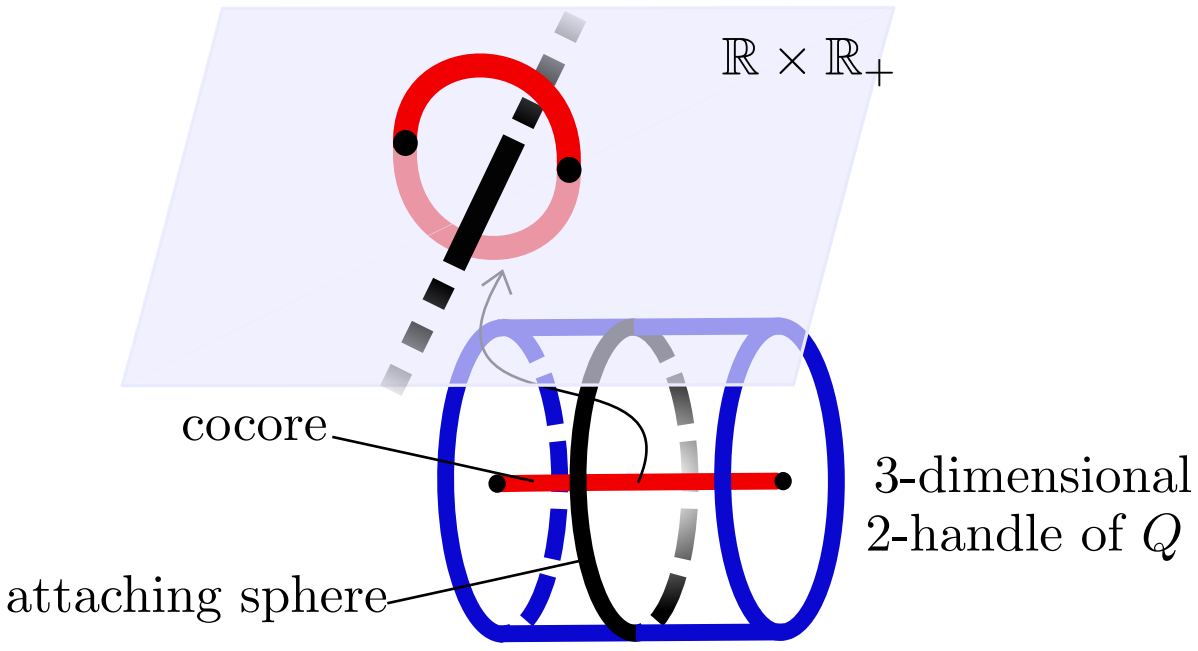
\begin{figure}[htbp]
    \centering
    \def\svgwidth{0.5\columnwidth}
\begingroup%
  \makeatletter%
  \providecommand\color[2][]{%
    \errmessage{(Inkscape) Color is used for the text in Inkscape, but the package 'color.sty' is not loaded}%
    \renewcommand\color[2][]{}%
  }%
  \providecommand\transparent[1]{%
    \errmessage{(Inkscape) Transparency is used (non-zero) for the text in Inkscape, but the package 'transparent.sty' is not loaded}%
    \renewcommand\transparent[1]{}%
  }%
  \providecommand\rotatebox[2]{#2}%
  \newcommand*\fsize{\dimexpr\f@size pt\relax}%
  \newcommand*\lineheight[1]{\fontsize{\fsize}{#1\fsize}\selectfont}%
  \ifx\svgwidth\undefined%
    \setlength{\unitlength}{462.50572865bp}%
    \ifx\svgscale\undefined%
      \relax%
    \else%
      \setlength{\unitlength}{\unitlength * \real{\svgscale}}%
    \fi%
  \else%
    \setlength{\unitlength}{\svgwidth}%
  \fi%
  \global\let\svgwidth\undefined%
  \global\let\svgscale\undefined%
  \makeatother%
  \begin{picture}(1,0.67776182)%
    \lineheight{1}%
    \setlength\tabcolsep{0pt}%
    \put(0,0){\includegraphics[width=\unitlength,page=1]{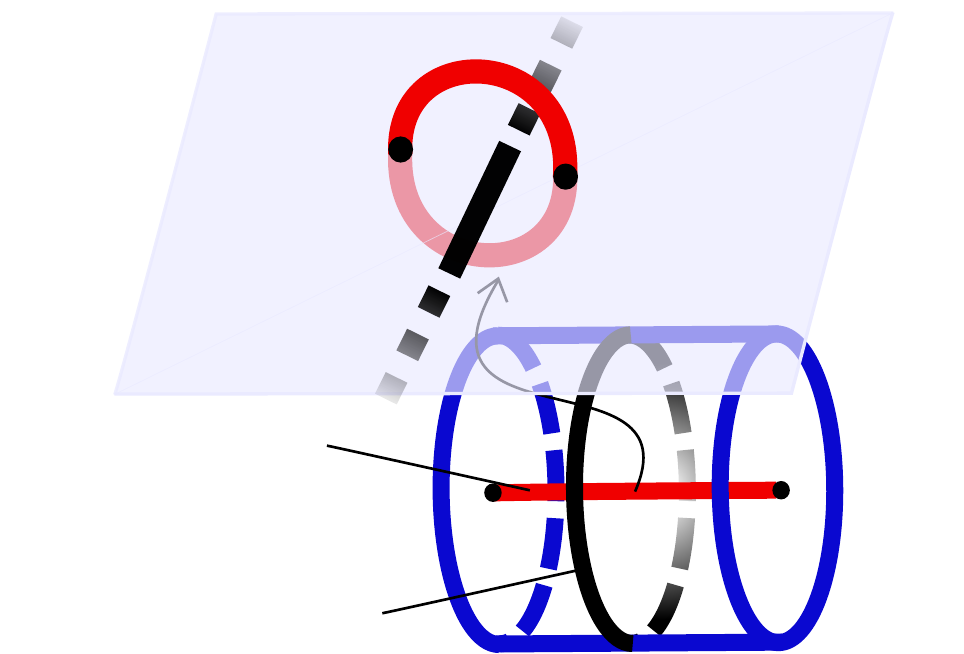}}%
    \put(-0.00255873,0.03225605){\color[rgb]{0,0,0}\makebox(0,0)[lt]{\lineheight{1.25}\smash{\begin{tabular}[t]{l}$\text{attaching sphere}$\end{tabular}}}}%
    \put(0.18136354,0.21195502){\color[rgb]{0,0,0}\makebox(0,0)[lt]{\lineheight{1.25}\smash{\begin{tabular}[t]{l}$\text{cocore}$\end{tabular}}}}%
    \put(0.89659158,0.09640857){\color[rgb]{0,0,0}\makebox(0,0)[lt]{\lineheight{1.25}\smash{\begin{tabular}[t]{l}$2\text{-handle of }Q$\end{tabular}}}}%
    \put(0.90511775,0.15756115){\color[rgb]{0,0,0}\makebox(0,0)[lt]{\lineheight{1.25}\smash{\begin{tabular}[t]{l}$3\text{-dimensional}$\end{tabular}}}}%
    \put(0.74624161,0.59421773){\color[rgb]{0,0,0}\makebox(0,0)[lt]{\lineheight{1.25}\smash{\begin{tabular}[t]{l}$\mathbb{R}\times\mathbb{R}_+$\end{tabular}}}}%
  \end{picture}%
\endgroup%

    \caption{A meridian of a $4$-dimensional $2$-handle of $Q\times I$.}
\end{figure}

The analogue of the result of Lemma~\ref{lmm:decompose} in which $P$ is empty, i.e.\ $B=\partial Q$, agrees with~\cite[Algorithm~3.7]{Hsueh_2024}.

\begin{algorithm}\label{alg:one}
Let $W=\operatorname{OB}(Q,B,\varphi)$ be a $4$-dimensional open book with boundary, and let $P=Q\cap\partial W$. Assume we are given 
\begin{itemize}
    \item a relative Heegaard diagram $(Q,P)$ without $3$-handles and
    \item for each $1$- and $2$-handle of $(Q,P)$, a representative in the sense of Section~\ref{sec submanifolds} of the image under $\varphi$ of its cocore (which is also framed in the case of $2$-handles).
\end{itemize}
 Then $W$ is represented by the following Kirby diagram:
 \begin{enumerate}[(i)]  
 \item Draw the Kirby diagram of a chapter $Q \times I$; i.e.\ the diagram of $Q$ in the blackboard $S^2 \times 0 \subset S^3$, where each $1$- and $2$-handle has the same attaching sphere and each $2$-handle has blackboard framing.
     \item For each $2$-handle of $(Q,P)$ with cocore $c$, add a further $2$-handle with framed attaching circle obtained by concatenating the framed arc corresponding to $c$ in the copy $\R \times \R_+\times \R_-$ with the framed arc corresponding to $\varphi(c)$ in the copy $\R \times \R_+ \times \R_+$, using identifications with $Q$ from Lemma~\ref{lmm:decompose}. 
     \item For each $1$-handle of $(Q,P)$ with cocore $D$, let $F$ be the union of $D$ in the  copy $\R \times \R_+ \times \R_-$ and the disk corresponding to $\varphi(D)$, in the copy $\R \times \R_+ \times \R_+$, using identification with $Q$ from Lemma~\ref{lmm:decompose}. Then $F$ is a planar surface with boundary circles obtained by framed parallel copies of the attaching circles obtained in Step $(ii)$ and represents a closed sphere in the surgery diagram. Attach a $3$-handle along this sphere. 
 \end{enumerate}
\end{algorithm}
\begin{proof}
    In view of~\eqref{eq:W} in Section~\ref{sec obwb}, we get a handle decomposition of $W$ from a handle decomposition of a chapter $Q \times I$ and gluing a relative handle decomposition $(\overline{Q \times I},Q \cup_B \overline{Q})$. We start with the handle decomposition of $Q\times I$ as given in Lemma~\ref{lmm:decompose}. Then take the dual of the relative handle decomposition of $(Q\times I,P\times I)$, which is a relative handle decomposition $(\overline{Q \times I},Q\cup_B \overline{Q})$ with only $2$- and $3$-handles. As explained in~\cite[Example~5.5.5]{GS_book}, the attaching spheres of the $2$-handles are given by $0$-framed unknots linking the attaching sphere of the corresponding $2$-handle precisely once. With the identification given in Lemma~\ref{lmm:decompose}, the gluing map is given by the identity map on $Q$ corresponding to $\R\times \R_+\times \R_-$ and by $\varphi$ on $Q$ corresponding to $\R\times \R_+\times \R_+$. 
    
    To describe the attaching spheres of the dual $3$-handles, first consider the case of trivial monodromy. The cocore disk of a relative $1$-handle of \((Q,P)\) need not be properly embedded in \(Q\), since its boundary may intersect the attaching regions of the relative $2$-handles. Doubling the cocore disk along the portions of its boundary contained in \(B\), and removing the tubular neighborhoods of the dual $2$-handle attaching circles, yields a planar surface whose boundary components are framed parallel copies of these circles. After attaching the dual $2$-handles, the boundary components are capped off by meridional disks of the corresponding surgery solid tori. The resulting sphere is the attaching sphere of the dual $3$-handle.

For nontrivial monodromy, we apply the gluing map \(\widehat{\varphi}\) simultaneously to the framed attaching circles of the dual $2$-handles and to these planar surfaces. The same procedure then gives the attaching spheres of the dual $3$-handles.
\end{proof}

\subsection{A relative Kirby diagram of \texorpdfstring{$(W,\partial W)$}{(W,dW)}}
We present an algorithm for constructing a relative Kirby diagram of an open book with boundary, generally involving fewer $1$-handles than Algorithm~\ref{alg:one}. Moreover, as for closed manifolds, it suffices to indicate the number of $3$-handles. A relative Kirby diagram of $(W,\partial W)$ is constructed from a surgery diagram of the boundary $\partial W$, where a page $P$ of the induced open book is represented, without introducing the handles used to construct $P$.

In contrast to Lemma~\ref{lmm:decompose}, the required input involves a relative handle decomposition of $(Q,P)$ with only $1$-and $2$-handles and a representation of the page $P$ in the surgery diagram of $\partial W$. We draw the handle diagram of $(Q,P) \times I$ into the representation $P_0 \subset S^3$ of $P$, i.e.\ the $1$- and $2$-handles have the same attaching sphere and the framing of the $2$-handles is determined by the normal vector field of $P_0$. Let $a \subset P$ be an attaching circle of one of its $2$-handles $h$. A standard meridian $\mu_h$ may be chosen so that, after surgery on $h$, it decomposes as
\[
\mu_h=c_h^{-}\cup c_h^{+},
\]
where $c_h^{-}$ and $c_h^{+}$ are the two copies of the cocore arc of the
corresponding $2$-handle of $(Q,P)$, lying in the two copies of $Q$ contained
in
\[
Q\cup_B \overline{Q}\subset\partial(Q\times I).
\]
The endpoints of these arcs are joined by short arcs contained in $B\times I$. Under the gluing map defining the second chapter, one copy of $Q$ is glued by
the identity and the other by $\varphi$. Accordingly, we define the
\emph{$\varphi$-altered meridian} of $h$ by
\begin{equation}\label{eq:alter_mu}
\mu_h^\varphi=c_h^{-}\cup\varphi(c_h^{+}),
\end{equation}
with the same connecting arcs in $B\times I$. We repeat the construction with a parallel push-off via the standard $0$-framing of $\mu_h$ to obtain a framing of the $\varphi$-altered meridian, which we call \emph{framed $\varphi$-altered meridian}.

\begin{algorithm}\label{alg:relative}
Let $W=\operatorname{OB}(Q,B,\varphi)$ be a compact $4$-manifold equipped with an open book with boundary $M=\partial W$, and let $P = Q \cap M$.
Assume we are given
\begin{itemize}
    \item a surgery diagram of $M$ in which the page $P\subset M$ is represented;
    \item a relative handle decomposition of $(Q,P)$ containing only $1$- and
      $2$-handles, whose attaching data are represented in the given copy of
      $P$; and
      \item for every $2$-handle of $(Q,P)$, a framed representative of the image
      under $\varphi$ of its cocore arc.
\end{itemize}

Then the following construction gives a relative Kirby diagram of $(W,M)$.

\begin{enumerate}[(i)]
\item Draw the relative Kirby diagram of
\[
(Q,P)\times I
\]
in the given representation of $P\subset M$. Thus every $1$-handle of
$(Q,P)$ gives a $4$-dimensional $1$-handle with the same attaching sphere,
and every $2$-handle gives a $4$-dimensional $2$-handle whose framing is
induced by the product structure, equivalently by a normal vector field to
$P$ in $M$.

\item For every $2$-handle $h$ of $(Q,P)$, add a further $2$-handle along its framed
$\varphi$-altered meridian~\eqref{eq:alter_mu}.

\item For every $1$-handle of the decomposition of $Q$ induced by $(Q,P)$,
add one $3$-handle.
\item Add a $4$-handle.
\end{enumerate}
In particular the attaching spheres of the $3$- and $4$-handles need not be specified.
\end{algorithm}

\begin{proof}
We use the decompositions into chapters as above~\eqref{eq:W} and~\eqref{eq:pW}. Since the page $P\subset M$ is already represented in the given surgery
diagram, we  attach the product of the relative handle decomposition of
$(Q,P)$ to a neck $\partial W \times I \subset W$ directly onto the corresponding subspace $P\times I\subset M$. This
gives the handles in Step~(i) and constructs 
\begin{equation}\label{eq:onlyfirst}
    \partial W \times I \cup_{P\times I} Q \times I\,.
\end{equation}
It remains to attach the second chapter. This chapter is attached as the dual of the handle decomposition of $Q \times I$ to~\eqref{eq:onlyfirst}. Since $(Q,P)$ contains only $1$- and $2$-handles, the underlying decomposition of $Q$ does as well, and hence the dual
\[\big(Q\times I,\partial (Q\times I)\big)\,,\]
contains only $2$-, $3$-  and $4$-handles, with precisely one $4$-handle. Each original $2$-handle gives a dual
$2$-handle attached along a standard $0$-framed meridian, and each original
$1$-handle gives a dual $3$-handle.

Before applying the gluing map, the meridian of a $2$-handle is the union of
the two cocore arcs
\[
c_h^{-}\cup c_h^{+}
\]
in the two copies of $Q$. The gluing map is the identity on one copy and
$\varphi$ on the other. Consequently, the attaching circle of the dual
$2$-handle becomes
\[
c_h^{-}\cup\varphi(c_h^{+}),
\]
which is precisely the $\varphi$-altered meridian used in Step~(ii).

Thus the handles in Steps~(i)--(iv) give the first chapter together with the
upside-down handle decomposition of the second chapter, glued by
$\hat\varphi$. The resulting relative handle decomposition therefore
represents $(W,M)$.
\end{proof}

\begin{example}[An open book on $D^4$]\label{ex open book}
The page $Q=D^2 \times S^1$ is a solid torus and the binding 
$B=B_0 \sqcup B_1\subset \partial Q \cong S^1 \times S^1$ is the disjoint union of a disk $B_0\cong D^2$ and an annulus $B_1:=[0,1] \times S^1$ for some arc $[0,1] \subset S^1$. Let $P = \partial Q\remove{B}$ be its exterior, as shown in Figure~\ref{fig:page}, which is the page of the open book on the boundary. 

\begin{figure}[htbp]
    \begin{subfigure}{0.4\textwidth}
        \centering
    \def\svgwidth{0.9\columnwidth}
\begingroup%
  \makeatletter%
  \providecommand\color[2][]{%
    \errmessage{(Inkscape) Color is used for the text in Inkscape, but the package 'color.sty' is not loaded}%
    \renewcommand\color[2][]{}%
  }%
  \providecommand\transparent[1]{%
    \errmessage{(Inkscape) Transparency is used (non-zero) for the text in Inkscape, but the package 'transparent.sty' is not loaded}%
    \renewcommand\transparent[1]{}%
  }%
  \providecommand\rotatebox[2]{#2}%
  \newcommand*\fsize{\dimexpr\f@size pt\relax}%
  \newcommand*\lineheight[1]{\fontsize{\fsize}{#1\fsize}\selectfont}%
  \ifx\svgwidth\undefined%
    \setlength{\unitlength}{441.73464798bp}%
    \ifx\svgscale\undefined%
      \relax%
    \else%
      \setlength{\unitlength}{\unitlength * \real{\svgscale}}%
    \fi%
  \else%
    \setlength{\unitlength}{\svgwidth}%
  \fi%
  \global\let\svgwidth\undefined%
  \global\let\svgscale\undefined%
  \makeatother%
  \begin{picture}(1,0.48277227)%
    \lineheight{1}%
    \setlength\tabcolsep{0pt}%
    \put(0,0){\includegraphics[width=\unitlength,page=1]{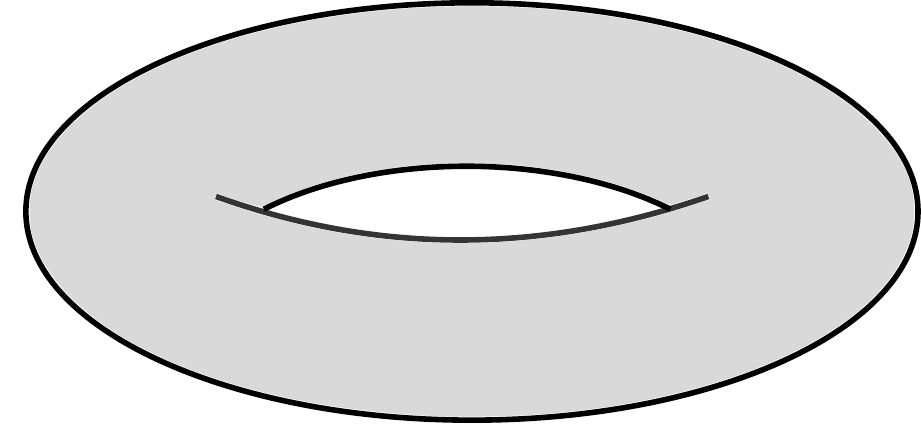}}%
    \put(0.91789676,0.4280323){\color[rgb]{0,0,0}\makebox(0,0)[t]{\lineheight{10}\smash{\begin{tabular}[t]{c}$P$\end{tabular}}}}%
    \put(0,0){\includegraphics[width=\unitlength,page=2]{boundary_splitting.pdf}}%
    \put(0.18194218,0.00718269){\color[rgb]{0,0,0}\makebox(0,0)[t]{\lineheight{10}\smash{\begin{tabular}[t]{c}$B_1$\end{tabular}}}}%
    \put(0,0){\includegraphics[width=\unitlength,page=3]{boundary_splitting.pdf}}%
    \put(0.06269451,0.07137694){\color[rgb]{0,0,0}\makebox(0,0)[t]{\lineheight{10}\smash{\begin{tabular}[t]{c}$B_0$\end{tabular}}}}%
    \put(0,0){\includegraphics[width=\unitlength,page=4]{boundary_splitting.pdf}}%
  \end{picture}%
\endgroup%

    \subcaption{Splitting of the boundary $\partial Q=B\cup P$. ($\partial S$ is contained in $P$.)}
    \label{fig:page}

    \end{subfigure}
    \hfill
    \begin{subfigure}{0.4\textwidth}
        \centering
        \def\svgwidth{0.9\columnwidth}
\begingroup%
  \makeatletter%
  \providecommand\color[2][]{%
    \errmessage{(Inkscape) Color is used for the text in Inkscape, but the package 'color.sty' is not loaded}%
    \renewcommand\color[2][]{}%
  }%
  \providecommand\transparent[1]{%
    \errmessage{(Inkscape) Transparency is used (non-zero) for the text in Inkscape, but the package 'transparent.sty' is not loaded}%
    \renewcommand\transparent[1]{}%
  }%
  \providecommand\rotatebox[2]{#2}%
  \newcommand*\fsize{\dimexpr\f@size pt\relax}%
  \newcommand*\lineheight[1]{\fontsize{\fsize}{#1\fsize}\selectfont}%
  \ifx\svgwidth\undefined%
    \setlength{\unitlength}{430.66419226bp}%
    \ifx\svgscale\undefined%
      \relax%
    \else%
      \setlength{\unitlength}{\unitlength * \real{\svgscale}}%
    \fi%
  \else%
    \setlength{\unitlength}{\svgwidth}%
  \fi%
  \global\let\svgwidth\undefined%
  \global\let\svgscale\undefined%
  \makeatother%
  \begin{picture}(1,0.46975831)%
    \lineheight{1}%
    \setlength\tabcolsep{0pt}%
    \put(0.0560376,0.39383532){\color[rgb]{0,0,0}\makebox(0,0)[t]{\lineheight{10}\smash{\begin{tabular}[t]{c}$Q$\end{tabular}}}}%
    \put(0,0){\includegraphics[width=\unitlength,page=1]{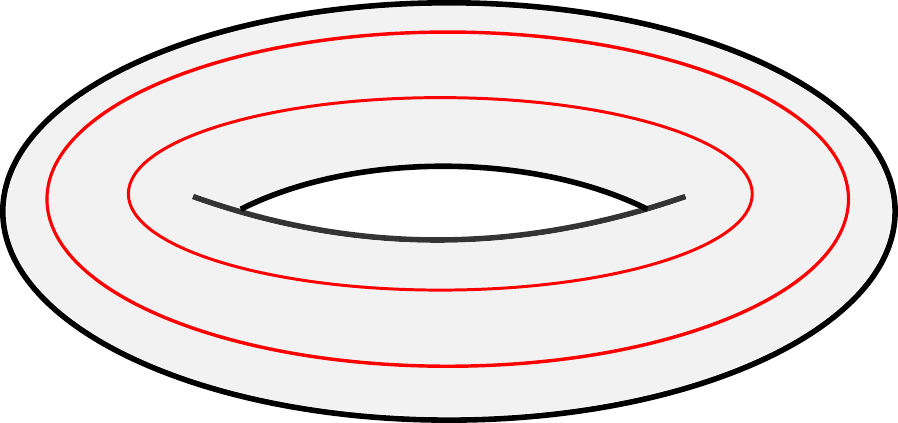}}%
    \put(0.88678013,0.23306695){\color[rgb]{1,0,0}\makebox(0,0)[t]{\lineheight{10}\smash{\begin{tabular}[t]{c}$S$\end{tabular}}}}%
    \put(0,0){\includegraphics[width=\unitlength,page=2]{annulus.pdf}}%
  \end{picture}%
\endgroup%

        \subcaption{$S$ is obtained by pushing the interior and boundary of the annulus $B_1$ into $Q$ and $P$, respectively.}
        \label{fig:annulus}
    \end{subfigure}
    \vspace{1em}
    
    \begin{subfigure}{\textwidth}
        \centering
        \def\svgwidth{0.9\columnwidth}
\begingroup%
  \makeatletter%
  \providecommand\color[2][]{%
    \errmessage{(Inkscape) Color is used for the text in Inkscape, but the package 'color.sty' is not loaded}%
    \renewcommand\color[2][]{}%
  }%
  \providecommand\transparent[1]{%
    \errmessage{(Inkscape) Transparency is used (non-zero) for the text in Inkscape, but the package 'transparent.sty' is not loaded}%
    \renewcommand\transparent[1]{}%
  }%
  \providecommand\rotatebox[2]{#2}%
  \newcommand*\fsize{\dimexpr\f@size pt\relax}%
  \newcommand*\lineheight[1]{\fontsize{\fsize}{#1\fsize}\selectfont}%
  \ifx\svgwidth\undefined%
    \setlength{\unitlength}{1107.07230215bp}%
    \ifx\svgscale\undefined%
      \relax%
    \else%
      \setlength{\unitlength}{\unitlength * \real{\svgscale}}%
    \fi%
  \else%
    \setlength{\unitlength}{\svgwidth}%
  \fi%
  \global\let\svgwidth\undefined%
  \global\let\svgscale\undefined%
  \makeatother%
  \begin{picture}(1,0.18268322)%
    \lineheight{1}%
    \setlength\tabcolsep{0pt}%
    \put(0,0){\includegraphics[width=\unitlength,page=1]{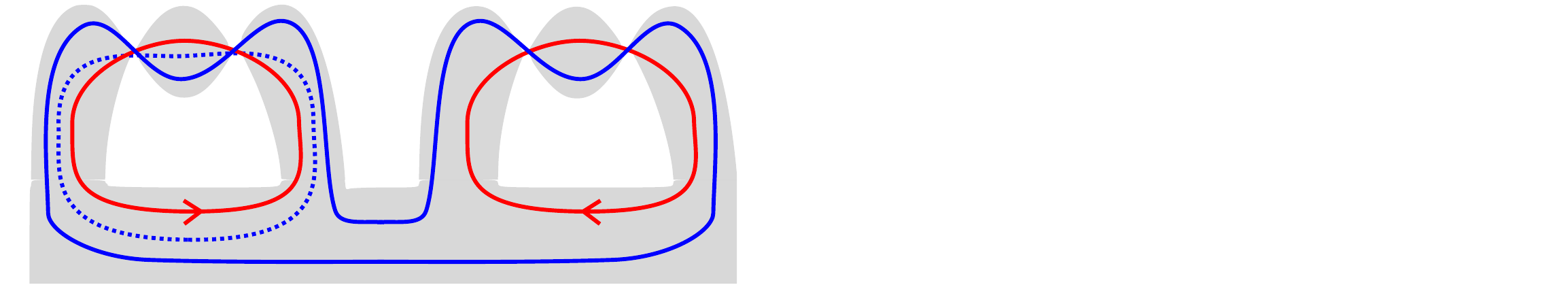}}%
    \put(0.28818782,0.02079479){\color[rgb]{0,0,1}\makebox(0,0)[lt]{\lineheight{1.25}\smash{\begin{tabular}[t]{l}$a$\end{tabular}}}}%
    \put(0.84051511,0.02079479){\color[rgb]{0,0,1}\makebox(0,0)[lt]{\lineheight{1.25}\smash{\begin{tabular}[t]{l}$a$\end{tabular}}}}%
    \put(0,0){\includegraphics[width=\unitlength,page=2]{induced_open_book_oppsign.pdf}}%
    \put(0.00195976,0.01055784){\color[rgb]{0,0,1}\makebox(0,0)[lt]{\lineheight{1.25}\smash{\begin{tabular}[t]{l}$\mu_a$\end{tabular}}}}%
    \put(0.66834376,0.04439335){\color[rgb]{0,0,1}\makebox(0,0)[lt]{\lineheight{1.25}\smash{\begin{tabular}[t]{l}$\mu_a^{\sigma_S}$\end{tabular}}}}%
    \put(0,0){\includegraphics[width=\unitlength,page=3]{induced_open_book_oppsign.pdf}}%
  \end{picture}%
\endgroup%

        \subcaption{On the left, we see the page $P$ represented in an empty surgery diagram of $S^3$ by a disk with two Hopf bands of opposite sign. Moreover, we see the attaching circle $a$ and its meridian $\mu_a$. On the right, we see the resulting Kirby diagram, with attaching circles $a$ and the altered meridian $\mu^{\sigma_S}_a$ with blackboard framing.}
        \label{fig:openbookD4}
    \end{subfigure}
    \caption{}
\end{figure}

Let $S \subset Q$ be a properly embedded annulus parallel to the annular
component $B_1$ (Figure~\ref{fig:annulus}). 
We consider the open book
\[
W=\operatorname{OB}(Q,B,\sigma_S),
\]
where $\sigma_S$ denotes the (positive) annulus twist along $S$, which  is defined on $\nu S \cong [0,1] \times S^1 \times [0,1]$, where $S$ is identified with $[0,1] \times S^1 \times \{\frac{1}{2}\}$ preserving the orientation, via
\[
[0,1] \times S^1 \times [0,1] \to [0,1] \times S^1 \times [0,1]\,,\qquad (r,\phi,t) \mapsto (r,\phi+\rho(t),t)\,,
\]
and extended by the identity outside of $\nu S$, where $\rho:[0,1]\to [0,1]$ is a smooth increasing function which  is identically \(0\) near \(0\) and identically \(1\) near \(1\). The restriction of the surface twist $\sigma_S$ to $P$ is isotopic to
the composition
\[
\left.\sigma_S\right|_P
=
\sigma_{\delta_+}\circ\sigma_{\delta_-}^{-1},
\]
where $\sigma_{\delta_\pm}$ denotes the Dehn twist along the curves $\delta_+$ and $\delta_-$, which are the two boundary components of $\partial S$, as depicted in Figure~\ref{fig:annulus}. Thus, the induced boundary open book
\[
\partial W
=
\operatorname{OB}
\bigl(P,\left.\sigma_S\right|_P\bigr)
\]
is obtained from the standard open book on $S^3$ with disk pages by two
stabilizations of opposite signs; see~\cite{Etnyre}. In particular, $\partial W$ is diffeomorphic to $S^3$ and $P$ is a fiber surface for the fibered link $\partial P$. 

We show that $\operatorname{OB}(Q,B,\sigma_S)$ is an open book on $D^4$ by applying Algorithm~\ref{alg:relative}. We represent $\partial W$ by the empty surgery diagram of $S^3$, such that the page $P$ is represented by a disk to which two stabilizing bands of opposite signs have been attached (see Figure~\ref{fig:openbookD4}). By construction, we have a relative handle decomposition $(Q,P)$ consisting of a single $2$-handle with attaching circle $a \subset P$ parallel to $\partial B_0$. The curve $a$ cuts $P$ into two connected components, the component containing $\partial B_1$, call it $S_0$, represents the annulus $S$. Since the two bands are attached with opposite sign, the resulting framing of $a$ is the blackboard framing, giving a $0$-framed unknot. The meridian $\mu_a$ of $a$ intersects $S_0$ in a single point transversely and, by Lemma~\ref{lmm:twist} with local arguments appropriately adapted to the annulus twist, we see that $\mu^{\sigma_S}_a=\sigma_S(\mu_a)$ is obtained from $\mu_a$ by inserting a copy of the core of $S$ (the dotted line in the diagram), equivalently, a curve parallel to either boundary component $\delta_\pm$ at the intersection point. We deduce that $\mu^{\sigma_S}_a$ is isotopic to an unknot disjoint from $a$ and hence $\mu^{\sigma_S}_a \cup a$ is a $0$-framed planar unlink. According to
Algorithm~\ref{alg:relative}, there are two $3$-handles corresponding to the two $1$-handles in the underlying handle decomposition of $Q$ canceling the two $2$-handles. Hence, $(W,\partial W)$ is represented by the empty relative Kirby diagram and $W$ is diffeomorphic to $D^4$.
\end{example}

\begin{remark}
    The four-sphere admits an open book decomposition, with the page given by a once-punctured solid torus and the monodromy given by a twist along an embedded torus in the once-punctured solid torus~\cite{Hsueh_2024}. This induces the open book on $D^4$ in Example~\ref{ex open book} by restriction to an embedded $D^4\subset S^4$, giving an example of a codimension-$0$ open book embedding; see Section~\ref{sec open book embedding}. The page $Q$ of $D^4$ embeds in the once-punctured solid torus (such that its exterior is also diffeomorphic to $Q$). The monodromy on $Q$, which is given by the twist along a properly embedded annulus in $Q$, is induced by the twist along a properly embedded torus in the page of the open book on $S^4$.
\end{remark}

\section{Exterior of twist roll spun $2$-knots}\label{sec twist roll spun knots}

\subsection{Twist roll spun knots as open book embeddings}\label{sec open book embedding}
We consider open books with boundary arising as the exterior of twist roll spun knots, which are open book embeddings of $S^2$ in $S^4$. Open book embeddings are also known as \emph{spun embeddings}~\cite{spun_embedding, Etnyre_Lekili}, a name derived from spun knots.

Given two open books $\operatorname{OB}(Q_1,\varphi_1)$ and $\operatorname{OB}(Q_2,\varphi_2)$, a \emph{page embedding} is a proper embedding $f\colon Q_2\rightarrow Q_1$ such that $\varphi_1 \circ f=f \circ \varphi_2$. A page embedding $f\colon Q_2\rightarrow Q_1$ induces an \emph{open book embedding} $\operatorname{OB}(Q_2,\varphi_2)\rightarrow \operatorname{OB}(Q_1,\varphi_1)$, where $(x,t)\mapsto(f(x),t)$ where we have implicitly assumed that the tubular neighborhood of \(f(Q_2)\) is invariant under \(\phi_1\). The exterior of the image of an open book embedding is an open book with nonempty boundary.

\begin{proposition}\label{prop:open_book_w_boundary}
    Let $F\colon \OB(Q_2,\varphi_2)\to\OB(Q_1,\varphi_1)$ be an open book embedding induced by a page embedding $f\colon Q_2\rightarrow Q_1$. Then the exterior of the image $$\OB(Q_1,\varphi_1)\remove{F\big(\OB(Q_2,\varphi_2)\big)}$$ is diffeomorphic to an open book with boundary $$\OB\big(Q_1\remove{f(Q_2)}, \partial Q_1\remove{f(\partial Q_2)},\varphi_1|_{Q_1\remove{f(Q_2)}}\big).$$
\end{proposition}
\begin{proof}
    The exterior $$\OB(Q_1,\varphi_1)\remove{F\big(\OB(Q_2,\varphi_2)\big)}$$
    is given by 
    $$\big(Q_1\times[0,1]/\sim\big)\remove{\big(f(Q_2)\times[0,1]/\sim\big)}=\big(Q_1\remove{f(Q_2)}\big)\times[0,1]/\sim',$$
    where $(x,1)\sim'(\varphi_1(x),0)$ for all $x\in Q_1\remove{f(Q_2)}$ and
    $(x,t)\sim'(x,t')$ for all $t,t'\in[0,1]$ and
    $$x\in \partial Q_1\remove{\partial f(Q_2)}=\partial Q_1\remove{f(\partial Q_2)}.$$
    By definition, $\big(Q_1\remove{f(Q_2)}\big)\times[0,1]/\sim'$ is an open book with page $Q_1\remove{f(Q_2)}$ and binding $\partial Q_1\remove{f(\partial Q_2)}$.
\end{proof}

We refer to~\cite{codimension1, Lawande} for a rich source of codimension-$1$ open book embeddings. In particular, Lawande and Saha construct for each closed $3$-manifold an open book embedding in $\#^iS^2\times S^2\#^j S^2\tilde{\times}S^2$ for some $i,j\in\Z_{\geq0}$.

Given a knot $K \subset S^3$, let $K^\circ \subset D^3$ denote the associated \emph{tangle of $K$}. That is, choose an embedding of a small ball $\varphi\colon D^3 \hookrightarrow S^3$ such that $\varphi(D^3) \cap K$ is trivial, namely a single arc that is isotopic, relative to its endpoints, to a boundary parallel arc in $\varphi(D^3)$. The tangle is then given by
\[
K^\circ = K \setminus \operatorname{int} \varphi(D^3) \subset S^3 \setminus \operatorname{int} \varphi(D^3) \cong D^3\,.
\]
The isotopy class of $K^\circ\subset D^3$ is independent of the choice of $\varphi$, which we suppress from the notation.

We denote by $$E(K)= S^3 \remove{K} = D^3 \remove{K^\circ}$$
the knot exterior and the corresponding tangle exterior by forgetting the corners.

We describe the twist roll spinning
construction following~\cite{branchedcoverstwistrollspun} and Litherland's definition~\cite{lit79}; see also~\cite{Knot_spinning, Kamada}. For integers $m,n\in\mathbb Z$, let
\[
\Phi_{m,n}\colon D^3\longrightarrow D^3
\]
be a diffeomorphism supported in a small neighborhood of the torus
\[
S=\partial\big(\nu(\partial D^3\cup K)\big),
\]
which is parameterized by
\[
S=\mu(K)\times\lambda(K),
\]
where $\mu(K)$ and $\lambda(K)$ denote the meridional and longitudinal directions, respectively. In coordinates
\[
(\theta_1,\theta_2,t)
\in \mu(K)\times\lambda(K)\times[0,1],
\]
the diffeomorphism is given by
\[
\Phi_{m,n}(\theta_1,\theta_2,t)
=
\big(
\theta_1+2\pi m\rho(t),\,
\theta_2+2\pi n\rho(t),\,
t
\big)\,,
\]where $\rho:[0,1]\to [0,1]$ is smooth increasing function which is identically \(0\) near \(0\) and identically \(1\) near \(1\). We extend $\Phi_{m,n}$ to a monodromy map on $D^3$ using the identity map such that the diffeomorphism restricts to the identity on $\partial D^3$ and on $K^\circ$.

\begin{definition}
    The $m$-twist $n$-roll spin of a knot $K\subset S^3$, or the \emph{twist roll spun $K$}, denoted by $\tau^m\rho^n(K)$, is given by 
    \[
    \begin{aligned}
    \big(S^4,\tau^m\rho^n(K)\big)
    &\cong
    \left(
    \frac{D^3\times[0,1]}
         {(x,1)\sim(\Phi_{m,n}(x),0)},
    \frac{K^\circ\times[0,1]}
         {(x,1)\sim(\Phi_{m,n}(x),0)}
    \right)
    \\
    &\qquad\cup
    (S^2\times D^2,\partial K^\circ\times D^2)
     \\
    &\cong\big(\OB(D^3,\Phi_{m,n}),\OB(K^\circ,\operatorname{id}_{K^\circ})\big).
    \end{aligned}
    \]
\end{definition}

\noindent As a special case of Proposition~\ref{prop:open_book_w_boundary}, we obtain the following.

\begin{figure}[htbp]
    \centering
    \def\svgwidth{0,7\columnwidth}
\begingroup%
  \makeatletter%
  \providecommand\color[2][]{%
    \errmessage{(Inkscape) Color is used for the text in Inkscape, but the package 'color.sty' is not loaded}%
    \renewcommand\color[2][]{}%
  }%
  \providecommand\transparent[1]{%
    \errmessage{(Inkscape) Transparency is used (non-zero) for the text in Inkscape, but the package 'transparent.sty' is not loaded}%
    \renewcommand\transparent[1]{}%
  }%
  \providecommand\rotatebox[2]{#2}%
  \newcommand*\fsize{\dimexpr\f@size pt\relax}%
  \newcommand*\lineheight[1]{\fontsize{\fsize}{#1\fsize}\selectfont}%
  \ifx\svgwidth\undefined%
    \setlength{\unitlength}{447.40592896bp}%
    \ifx\svgscale\undefined%
      \relax%
    \else%
      \setlength{\unitlength}{\unitlength * \real{\svgscale}}%
    \fi%
  \else%
    \setlength{\unitlength}{\svgwidth}%
  \fi%
  \global\let\svgwidth\undefined%
  \global\let\svgscale\undefined%
  \makeatother%
  \begin{picture}(1,0.4718408)%
    \lineheight{1}%
    \setlength\tabcolsep{0pt}%
    \put(0,0){\includegraphics[width=\unitlength,page=1]{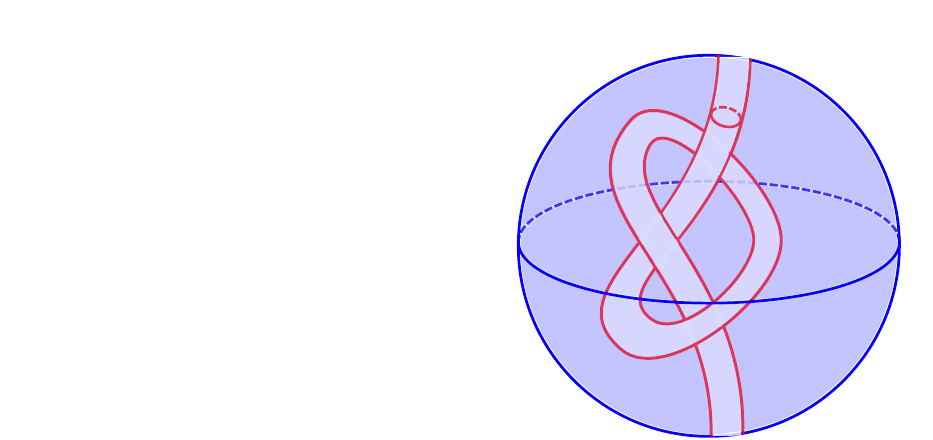}}%
    \put(0.32155534,0.45432076){\color[rgb]{0.10588235,0,1}\makebox(0,0)[lt]{\lineheight{1.25}\smash{\begin{tabular}[t]{l}$B=\partial D^3\setminus \operatorname{int}\nu f(\partial[0,1])$\end{tabular}}}}%
    \put(0.83630184,0.41268425){\color[rgb]{0.99215686,0,0}\makebox(0,0)[lt]{\lineheight{1.25}\smash{\begin{tabular}[t]{l}$P=\partial \nu f([0,1])$\end{tabular}}}}%
    \put(0,0){\includegraphics[width=\unitlength,page=2]{tangle_page_embedding.pdf}}%
    \put(0.21892057,0.07645741){\color[rgb]{0.99215686,0,0}\makebox(0,0)[lt]{\lineheight{1.25}\smash{\begin{tabular}[t]{l}$f([0,1])$\end{tabular}}}}%
  \end{picture}%
\endgroup%

    \caption{A tangle in $D^3$ and its exterior.}
    \label{fig:tangle_page_embedding}
\end{figure}

\begin{corollary}\label{cor:exterior}
The exterior $S^4\remove{\tau^m \rho^n(K)}$ of a twist roll spun knot admits an open book with boundary
\[
\OB(E(K), B,\Phi_{m,n})\,,
\]
with respect to the splitting of the boundary $\partial E(K)= B \cup P$, as shown in Figure~\ref{fig:tangle_page_embedding}, where
\[  B=\partial E(K) \cap \partial D^3\,,\qquad P = \partial E(K) \cap \partial \nu K^\circ\,.
\]
\end{corollary}
\begin{proof}
    Choose a proper embedding $f\colon [0,1]\to D^3$ such that $f([0,1])=K^\circ$, i.e.\ a tangle whose closure is the knot $K$. The $m$-twist $n$-roll spin of $K$ is a $2$-knot in $S^4$ that coincides with the image of the open book embedding $$F\colon\OB([0,1],\operatorname{id}) \cong S^2 \to \OB(D^3,\Phi_{m,n}),$$ induced by the page embedding $f$. Note that any self-diffeomorphism on $D^3$ that fixes the boundary pointwise is isotopic to the identity on $D^3$, through diffeomorphisms fixing the boundary pointwise~\cite{hatcher}. Therefore, $\OB(D^3,\Phi_{m,n})\cong S^4$. The corollary follows by Proposition~\ref{prop:open_book_w_boundary}.
\end{proof}

\subsection{Heegaard diagrams with peripheral data}
A Heegaard diagram with peripheral data of a knot $K$ is the required input for our algorithm for constructing Kirby diagrams of the exteriors of twist roll spun knots.
Algorithms~\ref{alg:diagram} and~\ref{alg:g1decomposition} below provide two constructions of Heegaard diagrams with peripheral data for a knot $K \subset S^3$, starting from different types of input data: a knot diagram and a doubly pointed Heegaard diagram, respectively. The peripheral data keeps track of the splitting on the boundary of the tangle exterior, as mentioned in Corollary~\ref{cor:exterior}.

\begin{definition}\label{def:Heegaard diagram with peripheral data}
    A \emph{Heegaard diagram with peripheral data} of $K$ is a tuple
    $$(\Sigma,\alpha,\beta;\mu,\lambda)\text{, where}$$
    \begin{enumerate}[(i)]
        \item $(\Sigma,\alpha,\beta)$ is a genus $g$ Heegaard diagram of the tangle exterior $E(K)$ corresponding to the splitting
            \[E(K) = C_\alpha\cup H_\beta\text{, with}\]
            \begin{itemize}
                \item $C_\alpha$ a compression body satisfying $\partial_- C_\alpha=\partial E(K)$ and determined by the attaching curves $\alpha=(\alpha_1,\ldots,\alpha_{g-1})$ in $\Sigma$ and 
                \item $H_\beta$ a handlebody determined by the attaching curves $\beta=(\beta_1,\ldots,\beta_g)$.
            \end{itemize}
        \item $(\mu,\lambda)$ are curves in $\Sigma\setminus \bigcup_i \alpha_i$ that represent a meridian and a Seifert longitude of $K$, respectively, in the associated surgery diagram. We say that  $\mu$ is in \emph{standard position}, if $\mu$ intersects $\beta_{i_0}$ transversely in a single point for some $i_0 \in \{1,\ldots, g\}$ and is disjoint from all other $\beta_i$ with $i\neq i_0$.
    \end{enumerate}
    Moreover, we say that $\beta$ is in \emph{standard position}, if $\Sigma$ is given in a planar representation, where for each handle there exists a unique $\beta$-curve intersecting its belt sphere transversely in one point, and this $\beta$-curve
is disjoint from the belt spheres of all other handles.
\end{definition} 
Let $(\Sigma,\alpha,\beta)$ be a Heegaard diagram of the tangle exterior $E(K)$ as in $(i)$ of Definition~\ref{def:Heegaard diagram with peripheral data} and $\mu$ a meridian in standard position. For later purposes, we compute the linking number $\ell k(K,s)$ of $K$ and a curve $s \subset \partial E(K)$ in terms of data of the diagram. Choose orientations of the $\alpha$- and $\beta$-curves and enumerate the curves so that $\mu\cdot \beta_1=1$. We denote the resulting intersection matrix by
\[
A=(\alpha_j\cdot\beta_i)_{i,j} \in \Z^{g\times (g-1)}\,.
\]

\begin{lemma}\label{lmm:linking}
There is a unique integral solution $m=(m_1,\ldots,m_g) \in \Z^g$  of
\[
A^Tm=0,
\qquad
m_1=1,
\]
and we have 
\begin{equation}\label{eq:linking}
    \ell k (K,s) = \sum_i m_i \big(s\cdot \beta_i\big)\,.
\end{equation}
\end{lemma}
\begin{proof} 
We claim that matrix multiplication $A\colon\Z^{g-1} \to \Z^g$ is injective and
\[\ker A^T \cong \Z\,,\]
where the condition $m_1=1$ uniquely determines the primitive generator. More precisely, we have the presentation
\[
H_1(E(K))
\cong
\frac{\mathbb Z\langle \beta_1,\ldots, \beta_g\rangle}
{\langle\partial\alpha_1,\ldots,\partial\alpha_{g-1}\rangle} \cong \operatorname{coker} A\,,
\]
where $\partial \alpha_i = \sum_j (\alpha_i \cdot \beta_j) \beta_j $. Since $\operatorname{coker} A$ is isomorphic to $H_1(E(K)) \cong \Z$ and $[\mu]$ which corresponds to $e_1=(1,0,\ldots,0)$ is sent to $1$,  we conclude that $\operatorname{rank} A= g-1$, $\ker A \cong 0$ and $\ker A^T \cong \Z$ generated by a unique element $m\in \Z^g$ with $m_1=1$. Moreover, the isomorphism between $\operatorname{coker} A$ and $\Z$ is induced by $$m^T\colon\Z^g \to \Z\,,\qquad (x_1,\ldots,x_g) \mapsto \sum_i m_i x_i.$$
Equation~\eqref{eq:linking} follows since any curve $s \subset \partial E(K)$ is presented by 
\[
[s]=\bigl[(s\cdot\beta_1,\ldots,s\cdot\beta_g)\bigr]
\in \operatorname{coker}(A)\,.\eqno\qed
\]
\renewcommand{\qed}{}
\end{proof}

\begin{algorithm}\label{alg:diagram}
Given an oriented knot diagram of a knot $K \subset S^3$ with $c\geq1$ crossings and arcs 
\[
a_1,\ldots,a_c \subset S^2\,,
\]
numbered consecutively according to the orientation of $K$. One obtains a Heegaard diagram with peripheral data  $(\Sigma,\alpha,\beta;\mu,\lambda)$ of $K$ as follows.
\begin{enumerate}[(i)]
\item For every arc, consider a pair of disks, one at each endpoint of the arc, and let $\Sigma$ denote the surface obtained from the $2$-sphere by surgery along these disks,
\item set $\beta=(\beta_1,\ldots,\beta_c)$, where the curve $\beta_i$ is represented by the arc $a_i$ considered as a closed curve on $\Sigma$ for each $i=1,\ldots,c$;
\item set $\alpha=(\alpha_1,\ldots,\alpha_{c-1})$, where the curve $\alpha_j$ is the boundary of a neighborhood of the short arc between the two endpoints of the arcs $a_j$ and $a_{j+1}$ near the crossing (cf.\ Figure~\ref{fig:Crossing}) for $j=1,\ldots,c-1$; 
\item $\mu$ is the boundary of a disk whose interior contains precisely one endpoint of one of the arcs and no other endpoint;

\item $\lambda$ is represented by arcs $\sigma_\mu^{-\ell}(s_1),s_2,\ldots,s_{c} \subset S^2 \setminus \bigcup_i \alpha_i$, where $\sigma_\mu$ denotes the right-handed Dehn twist along $\mu$ and $s_i$ is a short arc between the endpoints of $a_i$ and $a_{i+1}$ with $a_{c+1}=a_1$ and $\ell=\ell k(K,s)$ denotes the linking number of $K$ and the curve $s \subset \partial \nu K$ represented by the arcs $s_1,s_2,\ldots,s_c$ (cf.\ Lemma~\ref{lmm:linking}, note that in this case, we have $m_i=1$ for all $i=1,\ldots,c$ if the orientation of each $\beta_i$ is induced from an orientation of $K$. )
\end{enumerate}

\end{algorithm}

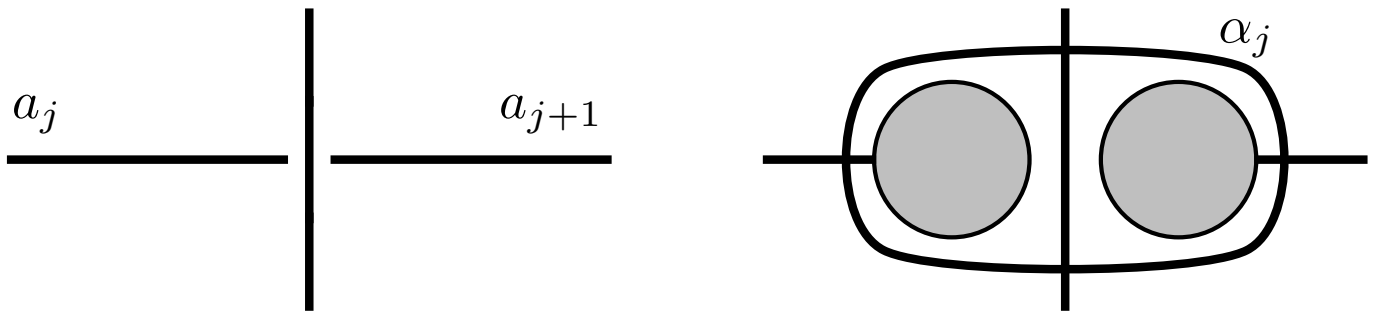
\begin{figure}
   \centering
     \begin{tikzpicture}
     \begin{knot}[
         clip width=5,
         flip crossing=1,
         ]
         \strand[ultra thick] (0,0)--(4,0);
         \strand[ultra thick] (2,-1)--(2,1);
     \end{knot}
         \draw[xshift=5cm, ultra thick] (1.25,0) circle [radius =.5];
         \fill[xshift=5cm,lightgray] (1.25,0) circle [radius =.5]; 
         \draw[xshift=5cm, ultra thick] (2,-1) -- (2,1);
         \draw[xshift=5cm, ultra thick] (2.75,0) circle [radius =.5];
         \fill[xshift=5cm,lightgray] (2.75,0) circle [radius =.5]; 
         \draw[xshift=5cm, ultra thick] (0,0)--(.75,0);
         \draw[xshift=5cm, ultra thick] (3.25,0)--(4,0);
         \draw[xshift=5cm, ultra thick] plot[smooth cycle] coordinates{(.8,-.6) (3.2,-.6) (3.2,.6) (.8,.6)};
         \node[xshift=5cm] at (3.2,0.8) {$\alpha_j$};
         \node[] at (0.2,0.3) {$a_{j}$};
         
         \node[] at (3.6,0.3) {$a_{j+1}$};
     \end{tikzpicture}
     \caption{A part of the Heegaard diagram for a knot exterior. On the left is a crossing of the knot diagram. On the right is the corresponding part in the Heegaard diagram $(\Sigma,\alpha,\beta)$. We add a curve that engulfs the disks at each endpoint of the involved arcs.}
     \label{fig:Crossing}
 \end{figure}

\begin{proof} The deduction of the Heegaard diagram is given in~\cite{knot_complement_handle_decomposition}. We repeat it for completeness and to justify the curves $\mu$ and $\lambda$. Decompose $S^3= D_- \cup_{S^2} D_+$ into two hemispheres along an equatorial $S^2 \subset S^3$.  Without loss of generality, we assume that $K_\pm := K\cap D_\pm \subset D_\pm$ is a trivial tangle of $c$ components and the knot diagram is obtained by projection onto $S^2$.  We define 
\[ H_\beta:= D_- \remove {K_-}\quad \text{and}\quad C_\alpha = D_+ \cup \nu K_- \setminus \operatorname{int} \nu' K\,,\]
where $\nu' K \subset \operatorname{int}\nu K$ is a smaller tubular neighborhood. One checks directly from the construction that 
\[
\partial_- C_\alpha = \partial \nu'K\,,\qquad \text{and}\qquad \partial_+C_\alpha=\partial H_\beta = \Sigma\,,\]
where $\Sigma$ is obtained from $S^2 = \partial D_\pm$ by surgery as described in Step~(i). Moreover,
\[
E(K) = C_\alpha \cup_\Sigma H_\beta\,,
\]
where since $K_- \subset D_-$ has $c$ components, $H_\beta$ is a handlebody of genus $c$. The boundary associated to its bridge disks which are also the cocore disks are precisely the curves $\beta=(\beta_1,\ldots,\beta_c)$ described in Step~(ii). 

There is a handle decomposition of $C_\alpha$ exactly as described by
Carter~\cite{knot_complement_handle_decomposition}. At every crossing a $2$-handle is attached along the
curve shown in Figure~\ref{fig:Crossing}. One of these $2$-handles cancels with the additional
$3$-handle, so only \((c-1)\) attaching
curves remain, namely the curves of Step~(iii).

It remains to identify the peripheral curves. The curve $\mu$ from
Step~(iv) bounds a meridional disk of $\nu'K$. By construction it is
disjoint from every $\alpha$-curve and intersects precisely one
$\beta$-curve transversely in a single point.

Finally, since a Dehn twist along $\mu$ amounts homologically to adding the curve $\mu$ we conclude that 
\[\ell k(K,\lambda) = \ell k(K,\sigma_\mu^{-\ell}(s)) = \ell k(K,s) - \ell = \ell -\ell =0\,.\]
We have $m_i=1$ for all $i$ since in Lemma~\ref{lmm:linking} the corresponding meridional generators all represent the same oriented generator of \(H_1(E(K))\) by the specified choice and thus the homomorphism to \(\mathbb Z\) sends each standard basis element to \(1\).
\end{proof}

\begin{remark}
    The Heegaard diagram with peripheral data obtained from Algorithm~\ref{alg:diagram} is usually not of minimal genus; hence, we perform handle cancellations before applying Algorithm~\ref{alg:nicemu} to get a Kirby diagram. Note that while performing these simplifications, we have to slide or isotope the (representatives of the) curves $\mu$ and $\lambda$ as well, so that there are no intersections with the $\alpha$-curves and that $\mu$ remains in standard position. Moreover, when canceling a $1$-handle of $\Sigma$, we replace the part of the $\lambda$ curve over the handle with the corresponding arc of the $\beta$-curve; see Section~\ref{sec examples} for a concrete example. 
\end{remark}

Next, we construct from a doubly pointed Heegaard diagram a Heegaard diagram with peripheral data.
 
\begin{algorithm}\label{alg:g1decomposition}
Given a doubly pointed Heegaard diagram $(\Sigma,\alpha,\beta;z,w)$ of a knot $K \subset S^3$, then $(\Sigma',\alpha',\beta';\mu,\lambda)$ is a Heegaard diagram with peripheral data of $K$ with $\mu$ in standard position, where
\begin{enumerate}[(i)]
    \item $\Sigma'$ is obtained from $\Sigma$ by surgery along a $1$-handle with attaching sphere $\{z,w\}$,
    \item $\alpha'=\alpha$,
    \item $\beta'=\beta \cup \{\kappa\}$ where $\kappa$ is represented by an embedded curve connecting $z$ and $w$ in the complement of $\beta$,
    \item $\mu$ is the boundary of a disk about $z$, and
    \item $\lambda$ is represented by $\sigma_\mu^{-\ell}(s)$; where $\sigma_\mu$ is the positive Dehn twist about $\mu$,  $s$ is an arc connecting $z$ to $w$ in the complement of the $\alpha$ curves and $\ell=\ell k(K,s)$ denotes the linking number of $K$ and the corresponding curve $s\subset \partial \nu K$ (cf.\ Lemma~\ref{lmm:linking}).
\end{enumerate}
\end{algorithm}
\begin{proof}
Let $$(S^3,K) = (H_\alpha,K_\alpha) \cup (H_\beta,K_\beta)$$ be the splitting associated to $(\Sigma,\alpha,\beta;z,w)$. We define $C_\alpha =\big( H_\alpha  \cup \nu K_\beta \big)\setminus \operatorname{int} \nu' K $ and $H_{\beta'} = H_\beta \remove{ K_\beta}$, where $\nu' K \subset \operatorname{int} \nu K$ denotes a closed tubular neighborhood of $K$ which is contained in the interior of $\nu K$. 

One checks directly from the construction that
\[
\partial_-C_\alpha=\partial\nu'K
\qquad\text{and}\qquad
\partial_+C_\alpha=\partial H'_\beta=\Sigma',
\]
where $\Sigma'$ is obtained from $\Sigma$ by surgery along a $1$-handle
with attaching sphere $\{z,w\}$. Moreover,
\[
E(K)=C_\alpha\cup_{\Sigma'}H'_\beta.
\]

Since $K_\alpha$ is disjoint from the cocore disks represented by the
$\alpha$-curves, these disks remain properly embedded compressing disks in
$C_\alpha$. Compressing $C_\alpha$ along all of them gives
\[
\partial\nu'K\times I.
\]
Hence $C_\alpha$ is a compression body with negative boundary
$\partial\nu'K$ and positive boundary $\Sigma'$, and its compressing curves
are precisely the curves in $\alpha$. Therefore
\[
\alpha'=\alpha.
\]

Since $K_\beta$ is a trivial arc in $H_\beta$, its complement
\[
H'_\beta=H_\beta\setminus\operatorname{int}\nu K_\beta
\]
is a handlebody of genus $(g+1)$. The cocore disks represented by the curves
in $\beta$ remain compressing disks for $H'_\beta$. Let $D_\beta$ be a
bridge disk for $K_\beta$, chosen disjoint from these cocore disks. Then
\[
D'_\beta=D_\beta\setminus\operatorname{int}\nu K_\beta
\]
is a compressing disk for $H'_\beta$. Its boundary is obtained by joining
an arc from $z$ to $w$ in $\Sigma\setminus\beta$ through the new tube and
is therefore the curve $\kappa$. The disks represented by
\[
\beta'=\beta\cup\{\kappa\}
\]
form a complete system of compressing disks for $H'_\beta$. It follows that
\[
(\Sigma',\alpha',\beta')
\]
is a Heegaard diagram of $E(K)$.

Let $\mu\subset\Sigma'$ be the boundary of a sufficiently small disk about
$z$. After the surgery defining $\Sigma'$, this curve is a meridian of the
new tube and hence represents the meridian of $K$. It is disjoint from all
curves in $\alpha'$ and from all curves in $\beta$, and it intersects
$\kappa$ transversely in precisely one point. Thus $\mu$ is in standard
position.

Finally, as before, we conclude that since a Dehn twist along $\mu$ amounts homologically to adding the curve $\mu$  
\[\ell k(K,\lambda) = \ell k(K,\sigma_\mu^{-\ell}(s)) = \ell k(K,s) - \ell = \ell -\ell =0\,.\eqno \qed\]
\renewcommand{\qed}{}
\end{proof}

\begin{remark}
See~\cite{Hom} for an algorithm to obtain a genus $(c+1)$ doubly pointed Heegaard diagram from a knot diagram with $c$ crossings. Combined with Algorithm~\ref{alg:g1decomposition}, this yields a genus $(c+2)$ Heegaard diagram equipped with peripheral data. In contrast, Algorithm~\ref{alg:diagram} produces a genus $c$ Heegaard diagram equipped with peripheral data. 
\end{remark}

\subsection{Images of curves and surfaces under monodromy}
Given a torus $T$ embedded into an ambient $3$-manifold $M$ with trivial normal bundle $\nu T$ and containing an oriented primitive curve $\tau\subset T$.  Choose an orientation-preserving identification \[\nu T\cong S^1\times S^1\times[0,1],\text{ sending }\tau \longmapsto \{0\}\times S^1\times\{\frac{1}{2}\}\,.\]
A \emph{(positive) torus twist in the direction of $\tau$} is a diffeomorphism $\sigma_{T,\tau}\colon M \to M$, supported in $\nu T$, given by 
    \begin{equation}\label{eq:torustwist}
        S^1 \times S^1 \times [0,1]\to S^1 \times S^1 \times [0,1] \qquad  
    (\theta,\phi,t)\longmapsto
    (\theta,\phi+\rho(t),t)\,,
    \end{equation}
    where \(\rho\colon [0,1]\to [0,1]\) is a smooth increasing function identically \(0\) near \(0\) and identically \(1\) near \(1\).

\begin{figure}[htbp]
    \centering
    \def\svgwidth{0.7\columnwidth}
\begingroup%
  \makeatletter%
  \providecommand\color[2][]{%
    \errmessage{(Inkscape) Color is used for the text in Inkscape, but the package 'color.sty' is not loaded}%
    \renewcommand\color[2][]{}%
  }%
  \providecommand\transparent[1]{%
    \errmessage{(Inkscape) Transparency is used (non-zero) for the text in Inkscape, but the package 'transparent.sty' is not loaded}%
    \renewcommand\transparent[1]{}%
  }%
  \providecommand\rotatebox[2]{#2}%
  \newcommand*\fsize{\dimexpr\f@size pt\relax}%
  \newcommand*\lineheight[1]{\fontsize{\fsize}{#1\fsize}\selectfont}%
  \ifx\svgwidth\undefined%
    \setlength{\unitlength}{537.74659164bp}%
    \ifx\svgscale\undefined%
      \relax%
    \else%
      \setlength{\unitlength}{\unitlength * \real{\svgscale}}%
    \fi%
  \else%
    \setlength{\unitlength}{\svgwidth}%
  \fi%
  \global\let\svgwidth\undefined%
  \global\let\svgscale\undefined%
  \makeatother%
  \begin{picture}(1,0.31784453)%
    \lineheight{1}%
    \setlength\tabcolsep{0pt}%
    \put(0,0){\includegraphics[width=\unitlength,page=1]{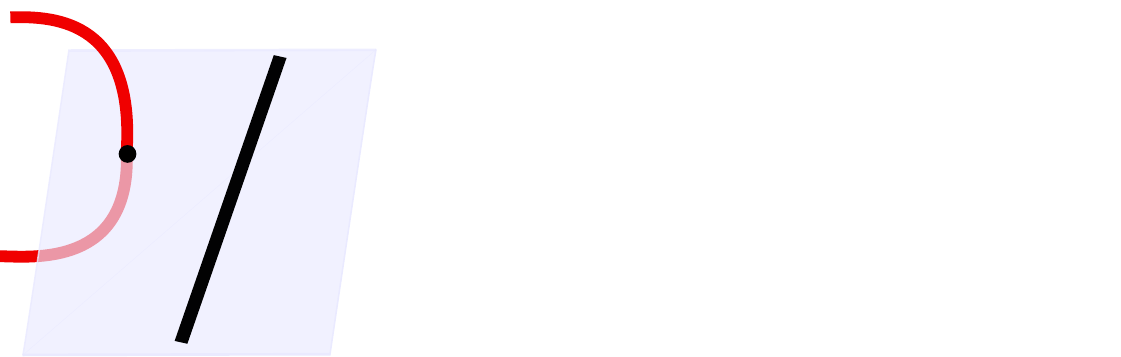}}%
    \put(0.33346294,0.20499744){\color[rgb]{0,0,0}\makebox(0,0)[lt]{\lineheight{1.25}\smash{\begin{tabular}[t]{l}$\mathbb{R}^2\times 0$\end{tabular}}}}%
    \put(0.05668699,0.1687627){\color[rgb]{0,0,0}\makebox(0,0)[lt]{\lineheight{1.25}\smash{\begin{tabular}[t]{l}$p_i$\end{tabular}}}}%
    \put(0,0){\includegraphics[width=\unitlength,page=2]{twisting.pdf}}%
    \put(0.88495317,0.03372644){\color[rgb]{0,0,0}\makebox(0,0)[lt]{\lineheight{1.25}\smash{\begin{tabular}[t]{l}$\tau$\end{tabular}}}}%
  \end{picture}%
\endgroup%
  
    \caption{The image of a curve under torus twist.}
    \label{fig:twistcurve}
\end{figure}

For our purposes, assume that the torus $T$ is represented in a surgery diagram
of $M$ by the blackboard $S^2 \times\{0\}$. Let $c \subset M$ be an embedded curve. After isotopy we assume that $c$ is given in
$\nu T \cong T\times I$ 
\[
c \cap T \times I = \bigcup_{i=1}^n\{p_i\} \times I\,.  \]
Choose $n$  pairwise disjoint curves $\tau_i$ each isotopic to $\tau$ in $T$ and containing a point $q_i \in \tau_i$. More specifically, we use finger moves of $c$ along the blackboard and are allowed to pass over $1$-handles but not over $2$-handles. Then we connect $\tau_i$ at $q_i$ to $c$ at $p_i$ via a band sum respecting the orientation, as indicated in Figure~\ref{fig:twistcurve}. The resulting curve represents $\sigma_{T,\tau}(c)$. If $c$ is framed, we simultaneously apply the same construction
to a small parallel copy representing its framing to obtain a framing of $\sigma_{T,\tau}(c)$. Note that near the blackboard the strands of both curves run parallel to each other along the blackboard except for short connecting arcs which introduce no additional twisting. Hence the framing coefficients remain unchanged.

Given an embedded surface $F \subset S^3$  with boundary and a framed link $L=\bigcup c_i \subset S^3$. We assume that each boundary component of $F$ is a
parallel copy of a component of $L$ with respect to
its framing, so that $F$ represents a closed surface
in the surgery diagram given by $L$ in the sense of
Section~\ref{sec submanifolds}. Moreover we assume that $F$ and $L$ intersect the blackboard $S^2 \times \{0\}$ transversely and in particular such that
\[ F\cap S^2 \times I=\Gamma\times I\,,\]
 where $\Gamma\subset S^2 \times \{0\}$ is the disjoint union of embedded arcs and circles. 
We regard $\Gamma$ as a graph with vertex set $L \cap S^2 \times \{0\}$,
 where an arc is considered incident to a vertex, if its corresponding endpoint lies in a small neighborhood of that vertex. In the diagram, we draw the boundary of the arc to be equal to the vertex.
We also allow auxiliary vertices obtained by subdividing the edges of $\Gamma$. In particular, we introduce an auxiliary vertex on each circle component of $\Gamma$ that does not yet contain a vertex.
After suitable  isotopy and subdivision, we additionally require that:
\begin{enumerate}
    \item There is a collection $\mathcal C$ of pairwise disjoint 
    curves each representing  curves isotopic in $T$ to $\tau$ and such that every vertex $p$ lies on a curve
    $\tau_p\in\mathcal C$.
    \item Each edge $e$ connecting distinct vertices $p$ and $q$ satisfies
    $\tau_p\neq\tau_q$, and its interior is disjoint from every curve in
    $\mathcal C$.
    \item Each loop edge $e$ based at a vertex $p$ either coincides with
    $\tau_p$ or intersects every curve in $\mathcal C$ transversely in
    precisely one point. 
\end{enumerate}

\begin{figure}[htbp]
    \centering
    \def\svgwidth{0.75\columnwidth}
\begingroup%
  \makeatletter%
  \providecommand\color[2][]{%
    \errmessage{(Inkscape) Color is used for the text in Inkscape, but the package 'color.sty' is not loaded}%
    \renewcommand\color[2][]{}%
  }%
  \providecommand\transparent[1]{%
    \errmessage{(Inkscape) Transparency is used (non-zero) for the text in Inkscape, but the package 'transparent.sty' is not loaded}%
    \renewcommand\transparent[1]{}%
  }%
  \providecommand\rotatebox[2]{#2}%
  \newcommand*\fsize{\dimexpr\f@size pt\relax}%
  \newcommand*\lineheight[1]{\fontsize{\fsize}{#1\fsize}\selectfont}%
  \ifx\svgwidth\undefined%
    \setlength{\unitlength}{463.69121401bp}%
    \ifx\svgscale\undefined%
      \relax%
    \else%
      \setlength{\unitlength}{\unitlength * \real{\svgscale}}%
    \fi%
  \else%
    \setlength{\unitlength}{\svgwidth}%
  \fi%
  \global\let\svgwidth\undefined%
  \global\let\svgscale\undefined%
  \makeatother%
  \begin{picture}(1,0.44716141)%
    \lineheight{1}%
    \setlength\tabcolsep{0pt}%
    \put(0,0){\includegraphics[width=\unitlength,page=1]{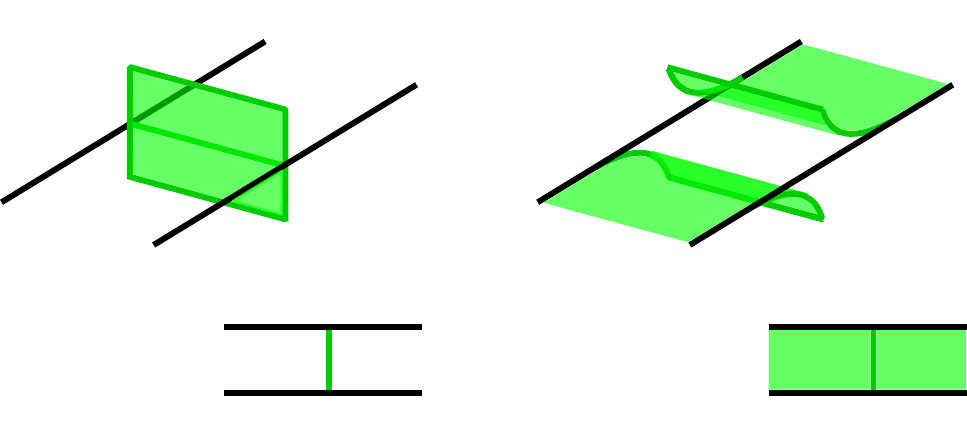}}%
    \put(0.30492819,0.41606638){\color[rgb]{0,0,0}\makebox(0,0)[t]{\lineheight{10}\smash{\begin{tabular}[t]{c}$\tau_p$\end{tabular}}}}%
    \put(0.46201223,0.36874886){\color[rgb]{0,0,0}\makebox(0,0)[t]{\lineheight{10}\smash{\begin{tabular}[t]{c}$\tau_q$\end{tabular}}}}%
    \put(0,0){\includegraphics[width=\unitlength,page=2]{surface_twist.pdf}}%
    \put(0.34064042,0.13519357){\color[rgb]{0,0,0}\makebox(0,0)[t]{\lineheight{10}\smash{\begin{tabular}[t]{c}$p$\end{tabular}}}}%
    \put(0.34064042,0.0090319){\color[rgb]{0,0,0}\makebox(0,0)[t]{\lineheight{10}\smash{\begin{tabular}[t]{c}$q$\end{tabular}}}}%
    \put(0,0){\includegraphics[width=\unitlength,page=3]{surface_twist.pdf}}%
  \end{picture}%
\endgroup%
    
    \caption{The image of a surface ($e\times I$) under torus twist. In the projection shown beneath, the green line indicates where the surface splits.}
    \label{fig:twistsurface}
\end{figure}

For each edge $e$ connecting distinct vertices $p$ and $q$, let
$A_e\subset T$ denote the annulus bounded by $\tau_p$ and $\tau_q$
and containing $e$. Replace $e\times I$ by the surface obtained by
cutting $A_e$ open along $e$ and sloping it in the direction of $\tau$,
as indicated in Figure~\ref{fig:twistsurface}.
If $e$ is a loop edge coinciding with $\tau_p$, leave $e\times I$
unchanged setwise. If $e$ is a dual loop edge, set $A_e=T$ and replace
$e\times I$ by the annulus obtained by cutting $T$ open along $e$
and sloping it in the direction of $\tau$ in the same manner.
In all cases, the replacements agree along the seams corresponding to common vertices.

Whenever several such surfaces  \(A_{e_1},\ldots,A_{e_n}\) overlap, the corresponding sheets are ordered as follows. Given a point \(r\) in their common interior, choose an oriented parallel copy \(\tau_r\) of \(\tau\) passing through \(r\) and contained in their common intersection, such that \(\tau_r\) intersects each edge \(e_i\) precisely once. Starting at \(r\), traverse \(\tau_r\) in the direction opposite to its orientation. The order in which the edges \(e_1,\ldots,e_n\) are encountered determines the order of the corresponding sheets from bottom to top.

\begin{lemma}\label{lmm:twist}
The above construction describes the image of a framed curve $c$ and a surface $F$ under the torus twist $\sigma_{T,\tau}$. In particular, the above conditions on the surface $F$ can always be obtained. 
\end{lemma}

\begin{proof}
In the case of a curve $c$, after the finger moves described above,
the image of each vertical arc $\{p_i\}\times I$ under $\sigma_{T,\tau}$
projects onto the corresponding parallel copy $\tau_i$, traversing
it once in the direction of $\tau$. This gives the band sum depicted
in Figure~\ref{fig:twistcurve}. Applying the same construction simultaneously to a framed
parallel copy of $c$ proves the assertion concerning framed curves.

We show that the conditions are obtainable. Choose a collection $\mathcal C$ of at least two pairwise disjoint parallel
copies of $\tau$ such that every vertex $p$ lies on a curve
$\tau_p\in\mathcal C$. After a suitable isotopy, we may assume that the
intersections of $\Gamma$ with the curves in $\mathcal C$ are finite,
except for loop edges coinciding with curves in $\mathcal C$. We leave
such parallel loop edges unchanged. Moreover, if a loop edge intersects
every curve in $\mathcal C$ transversely in precisely one point, we leave
it unsubdivided and refer to it as a dual loop edge.

Cut $T$ along the curves in $\mathcal C$ and subdivide all remaining
edges of $\Gamma$ at their intersections with these curves. Apart from
the parallel loop edges, the resulting portions of $\Gamma$ in each
complementary annulus are either spanning arcs or returning arcs,
depending on whether their endpoints lie on distinct boundary components
or on the same boundary component of the annulus. In particular, the
portions of the dual loop edges are spanning arcs.

Suppose that a complementary annulus $A$ contains a returning arc.
Choose an outermost returning arc $e$, as viewed from the opposite
boundary component. Introduce a parallel copy of that boundary component
in a sufficiently small collar and perform a finger move until it touches
an interior point of $e$. The finger can be chosen disjoint from all
other arcs: the spanning arcs, if present, cut $A$ into disks, and an
outermost returning arc based at a given boundary component can be
approached from the opposite boundary within the corresponding region,
avoiding the disks cut off by returning arcs based at either boundary.

Add the resulting curve to $\mathcal C$ and subdivide the edges at their
intersections with this curve, including the point of tangency with $e$,
except for the dual loop edges, which intersect the new curve
transversely in precisely one point. The returning arc $e$ is thereby
subdivided into two spanning arcs. Every previously spanning arc is
cut into two spanning arcs, and no new returning arcs are introduced.
Consequently, the total number of returning arcs decreases by one.
Repeating this construction finitely many times yields the required
conditions.

The isotopy of $\Gamma$ extends to an ambient isotopy in a
neighborhood of $T$, carrying $F$ and $L$ along. Since the portions of \(\Gamma\) in each complementary annulus are spanning arcs, we may choose product coordinates on these annuli such that each spanning arc intersects every intermediate level circle precisely once. Choosing these coordinates compatibly, we obtain coordinates as in~\eqref{eq:torustwist} in which the curves of \(\mathcal C\) are level circles of the form \(\{\theta_p\}\times S^1\).

Now let $e$ be an edge connecting vertices $p$ and $q$. By construction,
$e$ is a spanning arc of the annulus $A_e$ and meets each intermediate
level circle precisely once. By~\eqref{eq:torustwist}, we have
\[
  \sigma_{T,\tau}(e\times I)
  =\{(\theta,\varphi+\rho(t),t)\mid
      (\theta,\varphi)\in e,\ t\in I\}.
\]
Away from the cut along $e$ and the vertical strips over the endpoints,
this surface projects bijectively onto the interior of $A_e$ minus
$e$, with its height increasing in the direction of $\tau$. This is
precisely the replacement depicted in Figure~\ref{fig:twistsurface}. The replacements agree
along the common seams at auxiliary vertices, since each such seam
is the image of the same vertical arc under $\sigma_{T,\tau}$.

If \(e\) is a loop edge coinciding with \(\tau_p\), then~\eqref{eq:torustwist} immediately implies that \(e\times I\) is preserved setwise. If \(e\) is a dual loop edge, then \(e\) intersects every level circle precisely once, and the same argument applies with \(A_e=T\). In this case, the replacement is obtained by cutting \(T\) open along \(e\) and sloping the resulting annulus in the direction of \(\tau\).

Finally, let $r=(\theta,\varphi)$ lie in the common interior of several
annuli or tori $A_{e_1},\ldots,A_{e_n}$, away from their cuts, and let
$(\theta,\varphi_i)$ be the unique intersection of $e_i$ with the
intermediate circle $\tau_r=\{\theta\}\times S^1$. The height $t_i$
of the corresponding sheet over $r$ is determined by
\[
  \rho(t_i)=(\varphi-\varphi_i)\bmod 1\in(0,1).
\]
Choosing $\rho$ strictly increasing between its constant boundary
collars, the order of the heights $t_i$ from bottom to top is precisely
the order in which the edges $e_i$ are encountered when traversing
$\tau_r$ from $r$ in the direction opposite to $\tau$. This proves the
asserted replacement rule, including the ordering of overlapping sheets.
\end{proof}

\subsection{Algorithms}
We provide the proof of Theorem~\ref{thm main} after the following algorithm.

\begin{algorithm}[Non-relative version]\label{alg:nicemu}
Let $(\Sigma,{\alpha},{\beta};\mu,\lambda)$ be a Heegaard diagram with peripheral data of a knot $K \subset S^3$ such that $\mu$ is in standard position and let $m,n\in\mathbb Z$.
The following construction gives a Kirby diagram of  $E\bigl(\tau^m\rho^n(K)\bigr)$.

\begin{enumerate}[(i)]
\item\label{stp:nicemufirst} Draw the Kirby diagram of $E(K)\times I$ determined by the Heegaard
diagram of $E(K)$ in the blackboard
\[
S^2\times\{0\}\subset S^3.
\]
Thus each $1$- and $2$-handle has the same attaching sphere and each $2$-handle has blackboard framing.
\item\label{stp:nicemusecond} For every $2$-handle with attaching circle $a$, draw a standard meridian $\mu_a$ of $a$. 

\item For every $1$-handle other than the one corresponding to the unique \(\beta\)-curve intersecting \(\mu\), represent its belt sphere by a planar surface $F$ with boundary on framed parallel copies of the meridians $\mu_a$ from Step $(ii)$.
\end{enumerate}
After performing
the surgeries prescribed by the handles in Step~(i), the blackboard $S^2 \times \{0\}$
represents an embedded torus $T \subset  \partial (E(K) \times I)$ canonically identified with $\partial E(K)$ 
and the curves $\mu$ and $\lambda$ identified with curves in $S^2 \times \{0\}$ represent embedded curves on $T$, denoted by the same symbols. Finally apply the torus twists $\sigma_{T,\mu}^m \circ \sigma_{T,\lambda}^n$  simultaneously to the blackboard framed meridians $\mu_a$ and the surfaces $F$ above, using Lemma~\ref{lmm:twist}. Attach $2$- and $3$-handles along each resulting framed curve and sphere respectively. 
\end{algorithm}
\begin{proof}
Let
\[
E(K)=C_\alpha\cup_\Sigma H_\beta
\]
be the Heegaard splitting associated to the diagram $(\Sigma,\alpha,\beta)$, as in Definition~\ref{def:Heegaard diagram with peripheral data}. Decompose the boundary as
\[
\partial E(K)=B\cup P\,, \qquad\text{where }
B=\nu(\mu)\quad \text{and}\quad P=\partial E(K)\remove{B}.
\]
Since the meridian \(\mu\) is in standard position, the 1-handlebody \(H_\beta\) admits a handle decomposition consisting of a thickened annulus \(P\times I\) and the \(g-1\) 1-handles corresponding to the \(\beta\)-curves other than the unique \(\beta\)-curve intersecting \(\mu\). Attaching the \(g-1\) 2-handles corresponding to the curves \(\alpha\) then yields a relative handle decomposition of \((Q,P)\), where \(Q=E(K)\), without 3-handles.

We now apply Algorithm~\ref{alg:one} to the open book
\[
E(\tau^m\rho^n(K))
=
OB(Q,B,\Phi_{m,n}).
\]
Step~(i) produces the Kirby diagram of $E(K)\times I$, with handles drawn into the blackboard $\R^2 \times 0$ with one copy of $Q$ represented by $\R\times \R_+ \times \R_+$ up to a suitable diffeomorphism of the blackboard. We conclude that the boundary of this copy is represented by
\[
\mathbb{R} \times \mathbb{R}_{+}\times\{0\}\ \cup\ \mathbb{R}\times\{0\}\times\mathbb{R}_{+}.
\]
Perform an ambient isotopy supported in a neighborhood of the sector bounded by
$\mathbb{R}\times \{0\}\times\mathbb{R}_{+}$ and
$\mathbb{R}\times\mathbb{R}_{-}\times\{0\}$, fixing
$\mathbb{R}\times \mathbb{R}_{+}\times\{0\}$ pointwise and rotating
$\mathbb{R}\times \{0\}\times\mathbb{R}_{+}$ onto
$\mathbb{R}\times \mathbb{R}_{-}\times\{0\}$.
Since the isotopy is supported away from the attaching regions of the handles, it does not affect the handle decomposition. After the isotopy, the boundary torus is isotopic to the torus represented by the blackboard 
\[
\mathbb{R}\times \mathbb{R}\times\{0\},
\]
which is precisely the model used in Algorithm~\ref{alg:one}.

Finally, the relative handle decomposition of $(Q,P)$ contains $(g-1)$ $1$-handles. Therefore, Algorithm~\ref{alg:one} contributes one $3$-handle for each one of them, yielding Step~(iii). 
\end{proof}

\begin{remark}\label{rmk:dotted} \begin{enumerate}[(i)]
    \item There is an alternative construction of Algorithm~\ref{alg:nicemu} whenever $(m,n) \neq (0,0)$. Let $d=\gcd(m,n)$ and choose an embedded oriented representative
\[
s\subset\partial E(K)
\]
of the primitive class
\[
[s]=\frac{m}{d}[\mu]+\frac{n}{d}[\lambda] \in H_1(\partial E(K)).
\]
Then replace the $m$ twists in the direction of $\mu$ and $n$ twists in the direction of $\lambda$ by $d$ twists in the direction of $s$.
\item\label{stp:dottedsecond} Assume that $\beta$ is in standard position, as for example is the case  for the Heegaard diagram constructed by Algorithm~\ref{alg:diagram}. Then draw the $1$-handles in the Kirby diagram of Step~\textup{(i)} directly in dotted-circle notation. More precisely, for each
$\beta$-curve, replace the corresponding handle of $\Sigma$ by a dotted circle,
which is orthogonal to the blackboard, symmetric with respect to it, and whose
projection to the blackboard is the arc representing the $\beta$-curve. The planar surface $F$ representing its belt sphere is then represented by surfaces spanning the dotted circle (see Figure~\ref{fig:spun_trefoil_3_handle} for an example).
\item In the special case of 2-knot exteriors, one can alternatively avoid keeping track of the individual 3-handle attaching spheres by retaining the meridian $\mu$ as a marked curve in the Kirby diagram. Note that $\mu$ is preserved by both torus twists. If $W_2$ denotes the union of the handles of index at most two and $k$ is the number of $3$-handles, then
\[
\partial W_2\setminus\operatorname{int}\nu\mu
\cong (S^1\times D^2)\#^k(S^1\times S^2).
\]
The attaching spheres form a complete system of non-separating spheres in this complement, and such a system is unique up to isotopy and sphere slides, which follows by slightly generalizing the arguments from \cite{Laudenbach}. Thus, the marked Kirby diagram determines the exterior without explicitly specifying the attaching spheres. Nevertheless, in the examples below we describe these spheres explicitly to illustrate the general algorithm.
\end{enumerate}
\end{remark}

\begin{proof}[Proof of Theorem~\ref{thm main}]
Starting from a knot diagram with $c$ crossings, Algorithm~\ref{alg:diagram} produces a genus $c$ Heegaard diagram of the knot exterior with $c$ $\beta$-curves, hence $c$ $1$-handles, and $(c-1)$ $\alpha$-curves, hence $(c-1)$ original $2$-handles. Algorithm~\ref{alg:nicemu} then adds $(c-1)$ dual $2$-handles and $(c-1)$ $3$-handles.

Similarly, starting from a genus $g$ doubly pointed Heegaard diagram of a knot, Algorithm~\ref{alg:g1decomposition} produces a genus $(g+1)$ Heegaard diagram of the knot exterior with $(g+1)$ $\beta$-curves, hence $(g+1)$ $1$-handles, and $g$ $\alpha$-curves, hence $g$ original $2$-handles. Algorithm~\ref{alg:nicemu} then adds $g$ dual $2$-handles and $g$ $3$-handles, one for each $1$-handle except one.
\end{proof}

We now give another algorithm for the relative Kirby diagram of $E(\tau^m\rho^n(K))$ using Algorithm~\ref{alg:relative}, which does not require explicit $3$-handle attaching data.

\begin{algorithm}[Relative version]\label{alg:relnicemu}
Let \((\Sigma,\alpha,\beta;\mu,\lambda)\) be a Heegaard diagram with peripheral data of a knot $K$, with $\mu$ and $\beta$ in standard position and $n,m \in \mathbb{Z}$. 
\begin{enumerate}[(i)]
    \item Draw the Kirby diagram of $E(K)\times I$ as in Step~\ref{stp:nicemufirst} of Algorithm~\ref{alg:nicemu} using Step~\ref{stp:dottedsecond} of Remark~\ref{rmk:dotted}, replacing the dotted circle corresponding to the unique \(\beta\)-curve intersecting \(\mu\) by a 0-framed unknot \(U\), representing the surgery diagram of \(\partial E(\tau^m\rho^n(K))\).
   \item  Add the framed dual $2$-handles twisted by $\sigma_{T,\mu}^m\circ \sigma_{T,\lambda}^n$ as explained in Algorithm~\ref{alg:nicemu}.
   \item Add $g$ $3$-handles and one $4$-handle.
\end{enumerate}
The resulting diagram represents the relative handle decomposition of \(E(\tau^m\rho^n(K))\) relative to its boundary. The attaching spheres of the 3-handles need not be specified.
\end{algorithm}
\begin{proof} Set $W=E(\tau^m \rho^n(K))$ and $Q=E(K)$. By Corollary~\ref{cor:exterior} we have 
\[W= \OB(Q,B,\Phi_{m,n})\,.\]
    Since the monodromy is supported away from the boundary of $Q$, its restriction to $P$ is the identity. Consequently
    \[\partial W  =\OB(P,\operatorname{id}) \cong OB(S^1 \times I,\operatorname{id)  \cong S^1 \times S^2\,,}\]
    which is in particular independent of $m$, $n$.

We represent \(\partial W\) by surgery along a \(0\)-framed unknot \(U\). Choose \(U\) orthogonal to the blackboard and intersecting it transversely in two points, one in each half-blackboard. After surgery along \(U\), each half-blackboard represents an annular page of the standard open book on \(S^1\times S^2\).

As in the proof of Algorithm~\ref{alg:nicemu}, the relative handle decomposition of \((Q,P)\) consists of the \(g-1\) 1-handles corresponding to the \(\beta\)-curves disjoint from \(\mu\), together with the \(g-1\) 2-handles corresponding to the \(\alpha\)-curves. The distinguished 1-handle of the underlying non-relative handle decomposition of \(Q\) corresponds to the thickened annulus \(P\times I\).

In the relative construction of Algorithm~\ref{alg:relative}, the thickened annulus \(P\times I\) is already represented in the surgery diagram of \(\partial W\). Thus the relative Kirby diagram of \((Q,P)\times I\) is obtained from the Kirby diagram of \(Q\times I\) by replacing the dotted circle corresponding to the distinguished $1$-handle by the surgery component \(U\). This gives Step (i).

The relative double \(Q\cup_B Q\) is contained in the positive boundary of both the chapter \(Q\times I\) and the manifold
\[
(\partial W\times I)\cup_{P\times I}(Q\times I).
\]
Under this identification, the standard meridians of the relative $2$-handles, their product framings, and the peripheral torus in the interior of the upper copy of \(Q\) agree. Consequently, the framed \(\Phi_{m,n}\)-altered meridians in Algorithm~\ref{alg:relative} are obtained by the same torus twists as in Algorithm~\ref{alg:nicemu}. This proves Step (ii).

Finally, the underlying handle decomposition of \(Q\) contains \(g\) 1-handles and one $0$-handle. Algorithm~\ref{alg:relative} therefore contributes \(g\) dual $3$-handles and one dual $4$-handle. Since the resulting relative handle decomposition has empty positive boundary, the attaching spheres of the $3$-handles need not be specified.
\end{proof}

\begin{remark}
    Note that the relative Kirby diagram has handle count $(0,g-1,2g-2,g,1)$ whereas the non-relative Kirby diagram has handle count $(1,g,2g-2,g-1,0)$.
The surgery component \(U\) is not counted as a relative 2-handle. Both decompositions give Euler characteristic zero, as required.
\end{remark}

\section{Applications}\label{sec examples}

\subsubsection*{Knot diagram to Heegaard diagram}
\begin{figure}
    \centering
    \def\svgwidth{0.75\columnwidth}
    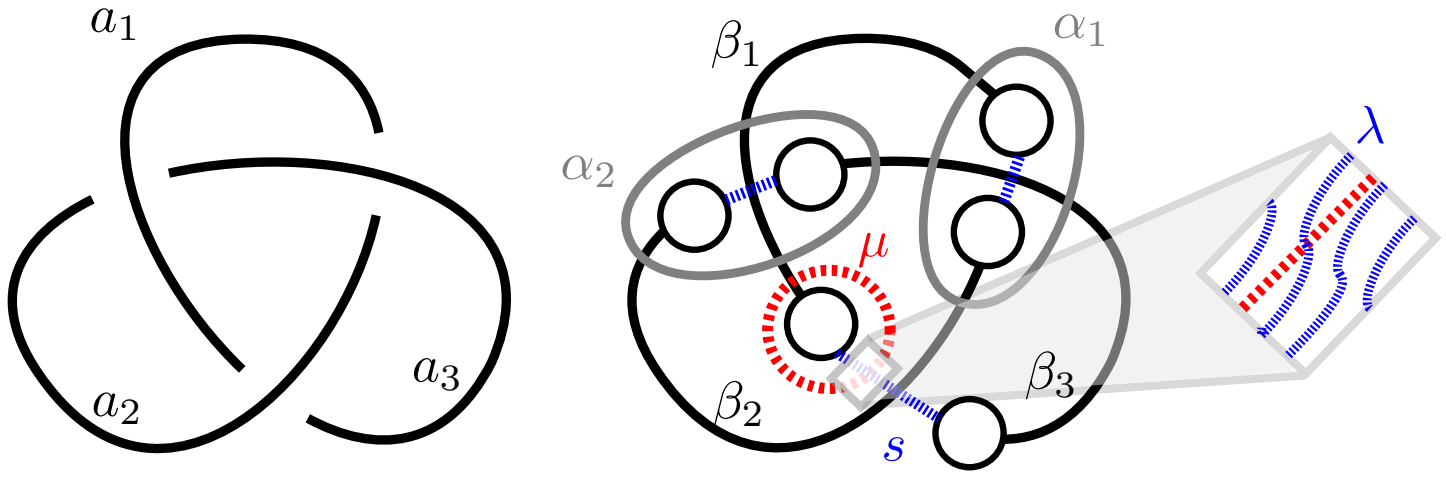
    \caption{From knot diagram to a Heegaard diagram with peripheral data $(\Sigma_3,\alpha,\beta;\mu,\lambda)$, where $\lambda$ is obtained from $s$ by three positive Dehn twists along $\mu$.}
    \label{fig:example1}
\end{figure}

We apply Algorithm~\ref{alg:diagram} with input a knot diagram of the trefoil knot to construct a Heegaard diagram with peripheral data. As shown in Figure~\ref{fig:example1}, we add a pair of disks, one at each endpoint of an arc, for all arcs, $a_1, a_2$ and $a_3$, in the given knot diagram. These arcs are then interpreted as closed loops on the boundary of a genus three handlebody, obtained from $D^3$ by attaching three $1$-handles along the pairs of disks, giving the $\beta$-curves. An $\alpha$-curve engulfs a pair of disks meeting at each crossing, except for one. We do not draw $\alpha_3$ as it has been chosen to cancel with the only $3$-handle of the knot exterior omitted from the figure. Up to this point, our algorithm recovers the one in~\cite{knot_complement_handle_decomposition}.

We add the red dashed circle to indicate a meridian $\mu$ of the knot in its exterior. The three blue dashed line segments labeled $s$ trace out the trefoil, forming a closed loop on the genus three Heegaard surface, running along the boundary of the three \handles{1}. Finally, the box zooming in on the intersection of $\mu$ and $s$ indicates how to obtain from $s$ the longitude $\lambda$ that is not drawn. Namely, replace $s$ by its image under three positive Dehn twists along $\mu$.

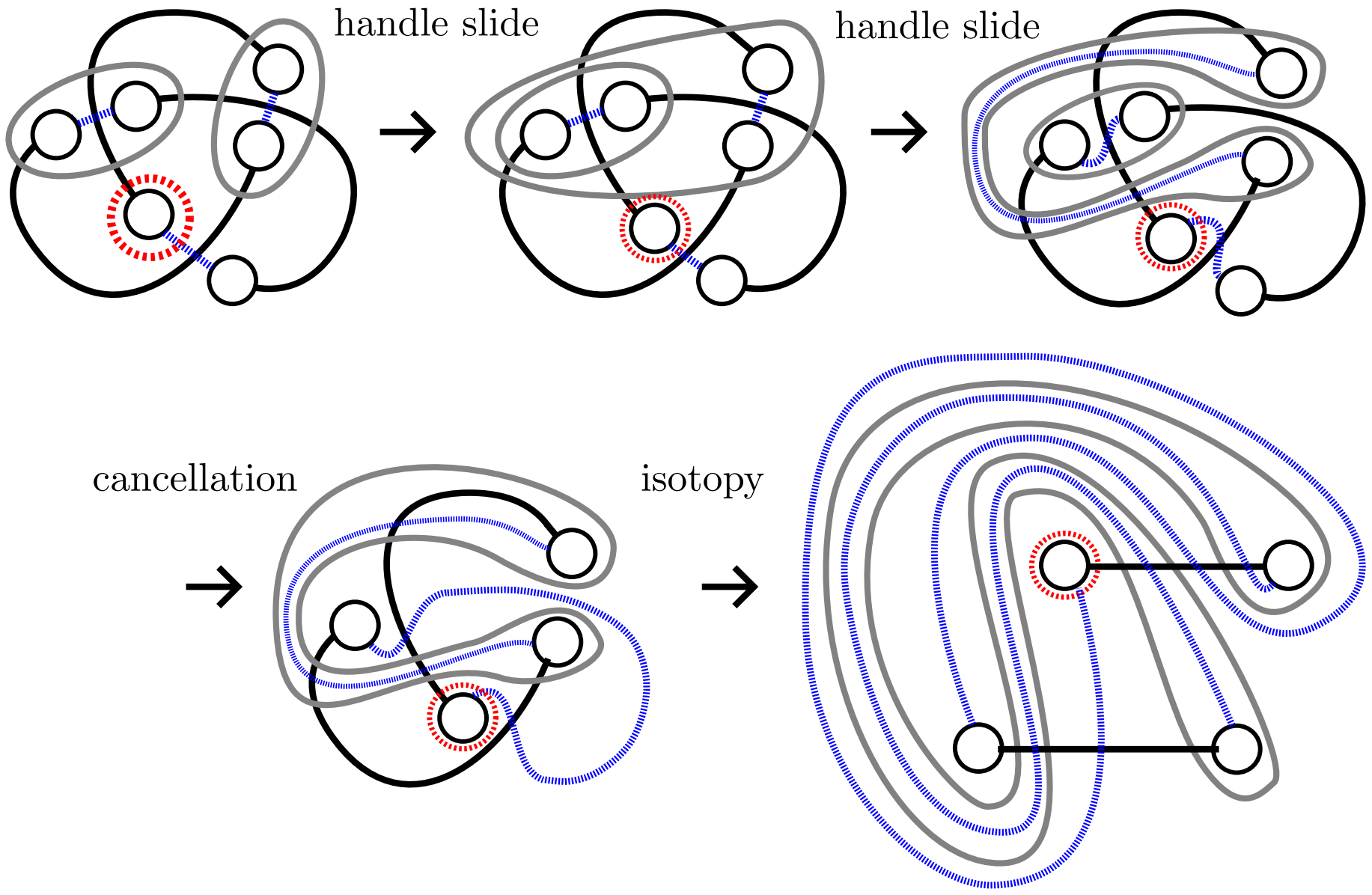
\begin{figure}[htbp]
    \centering
    \def\svgwidth{0.95\columnwidth}
\begingroup%
  \makeatletter%
  \providecommand\color[2][]{%
    \errmessage{(Inkscape) Color is used for the text in Inkscape, but the package 'color.sty' is not loaded}%
    \renewcommand\color[2][]{}%
  }%
  \providecommand\transparent[1]{%
    \errmessage{(Inkscape) Transparency is used (non-zero) for the text in Inkscape, but the package 'transparent.sty' is not loaded}%
    \renewcommand\transparent[1]{}%
  }%
  \providecommand\rotatebox[2]{#2}%
  \newcommand*\fsize{\dimexpr\f@size pt\relax}%
  \newcommand*\lineheight[1]{\fontsize{\fsize}{#1\fsize}\selectfont}%
  \ifx\svgwidth\undefined%
    \setlength{\unitlength}{749.46100671bp}%
    \ifx\svgscale\undefined%
      \relax%
    \else%
      \setlength{\unitlength}{\unitlength * \real{\svgscale}}%
    \fi%
  \else%
    \setlength{\unitlength}{\svgwidth}%
  \fi%
  \global\let\svgwidth\undefined%
  \global\let\svgscale\undefined%
  \makeatother%
  \begin{picture}(1,0.65513169)%
    \lineheight{1}%
    \setlength\tabcolsep{0pt}%
    \put(0,0){\includegraphics[width=\unitlength,page=1]{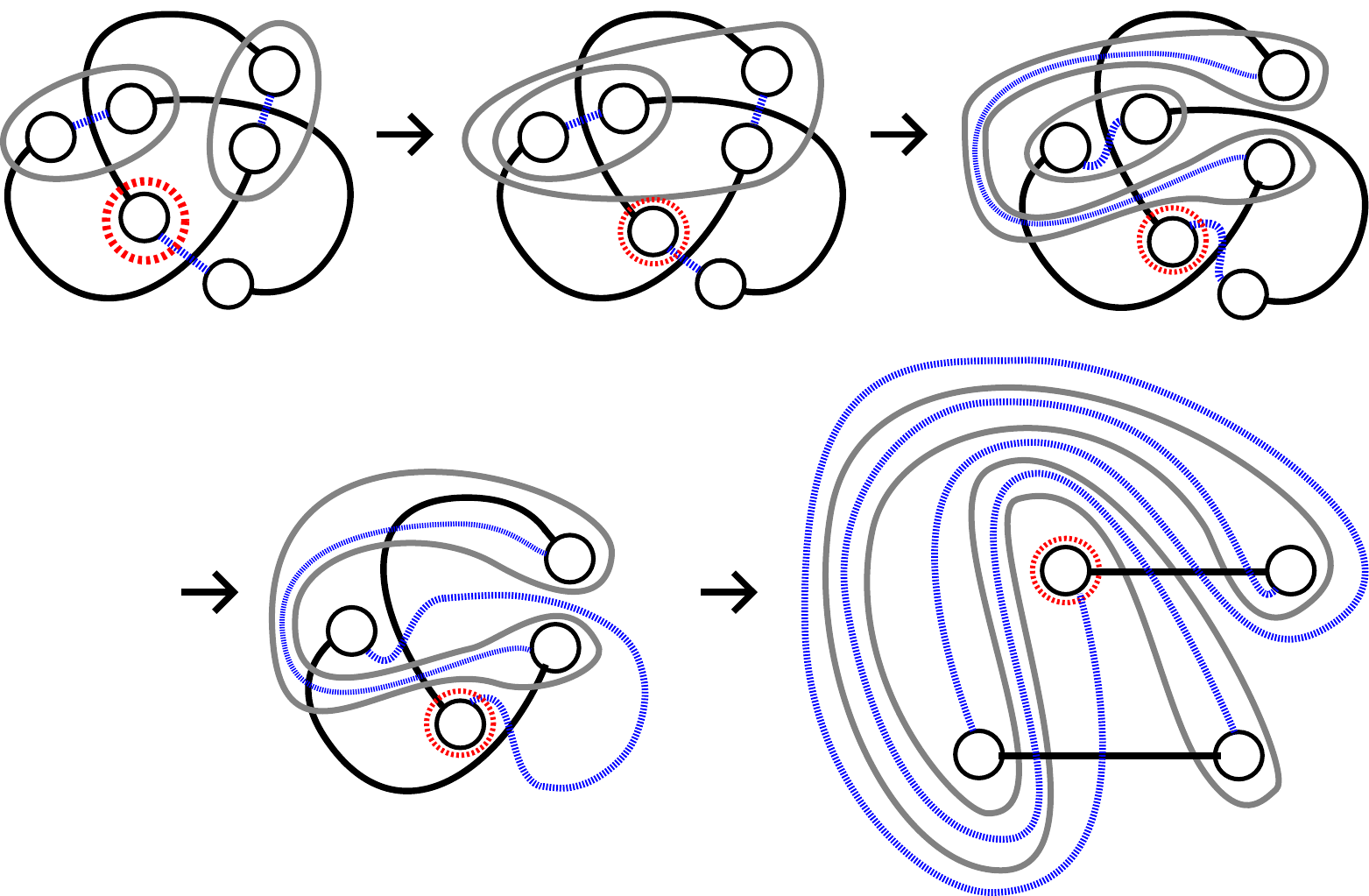}}%
    \put(0.24135504,0.6273139){\color[rgb]{0,0,0}\makebox(0,0)[lt]{\lineheight{1.25}\smash{\begin{tabular}[t]{l}$\text{handle slide}$\end{tabular}}}}%
    \put(0.60961855,0.62531246){\color[rgb]{0,0,0}\makebox(0,0)[lt]{\lineheight{1.25}\smash{\begin{tabular}[t]{l}$\text{handle slide}$\end{tabular}}}}%
    \put(0.06382926,0.29256918){\color[rgb]{0,0,0}\makebox(0,0)[lt]{\lineheight{1.25}\smash{\begin{tabular}[t]{l}$\text{cancellation}$\end{tabular}}}}%
    \put(0.46709386,0.29256918){\color[rgb]{0,0,0}\makebox(0,0)[lt]{\lineheight{1.25}\smash{\begin{tabular}[t]{l}$\text{isotopy}$\end{tabular}}}}%
  \end{picture}%
\endgroup%

    \caption{Simplifying the Heegaard diagram while keeping track of the peripheral data. ($s$ is drawn instead of $\lambda$.)}
    \label{fig:example2}
\end{figure}

We simplify the resulting Heegaard diagram to one with two $1$-handles and one $2$-handle through a sequence of handle slides, isotopies and a handle cancellation as shown in Figure~\ref{fig:example2}. We keep track of the peripheral data in this process. For simplicity, we draw $s$ instead of $\lambda$.

Note that the $1$-bridge genus of the trefoil is one. If one were given a minimal-genus doubly pointed Heegaard diagram of the trefoil, applying Algorithm~\ref{alg:g1decomposition} to it would also produce a Heegaard diagram with peripheral data consisting of two $1$-handles and one \handle{2}.

\subsubsection*{Kirby diagram of the exterior of the spun trefoil}
\begin{figure}[htbp]
        \centering
        \centering
        \def\svgwidth{0.45\columnwidth}
           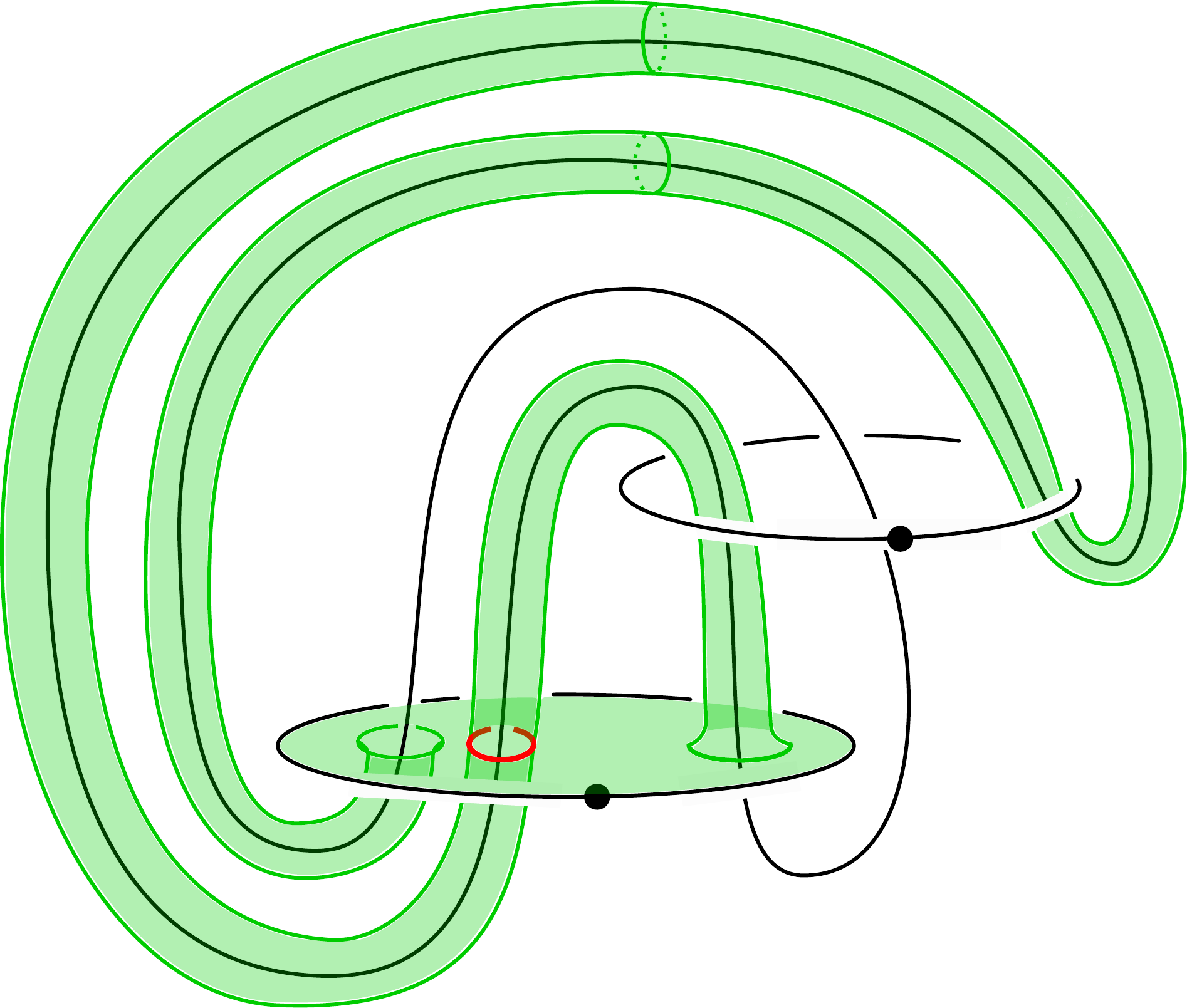
    \caption{A Kirby diagram of the exterior of the spun trefoil with two $1$-handles (dotted circles), two blackboard-framed $2$-handles ($a$ in black and $\mu_a$ in red) and one $3$-handle (green).}
    \label{fig:spun_trefoil_3_handle}
\end{figure}

To obtain a Kirby diagram of the exterior of the ($0$-twist $0$-roll) spun trefoil, we consider the Kirby diagram induced by the Heegaard diagram given in the final picture of Figure~\ref{fig:example2} and add a $0$-framed meridian of the $2$-handle. In this case, the peripheral data is superfluous as the monodromy is given by the identity map on the tangle exterior. The Kirby diagram obtained using Algorithm~\ref{alg:nicemu} is shown in Figure~\ref{fig:spun_trefoil_3_handle}. In the diagram in $\R^3$, the visible part of the attaching $2$-sphere of the $3$-handle consists of two tubes and a planar surface obtained by a three times punctured spanning disk of one of the dotted circles. We puncture at each intersection with $a$, the $2$-handle attaching circle in the blackboard (marked in black). The boundary of one of the punctures is the meridian $\mu_a$, the attaching circle of the dual $2$-handle (marked in red). The boundary of each of the other punctures is connected to $\mu_a$ by a tube which travels along $a$. 

\begin{figure}[htbp]
    \centering
    \def\svgwidth{0.65\columnwidth}
         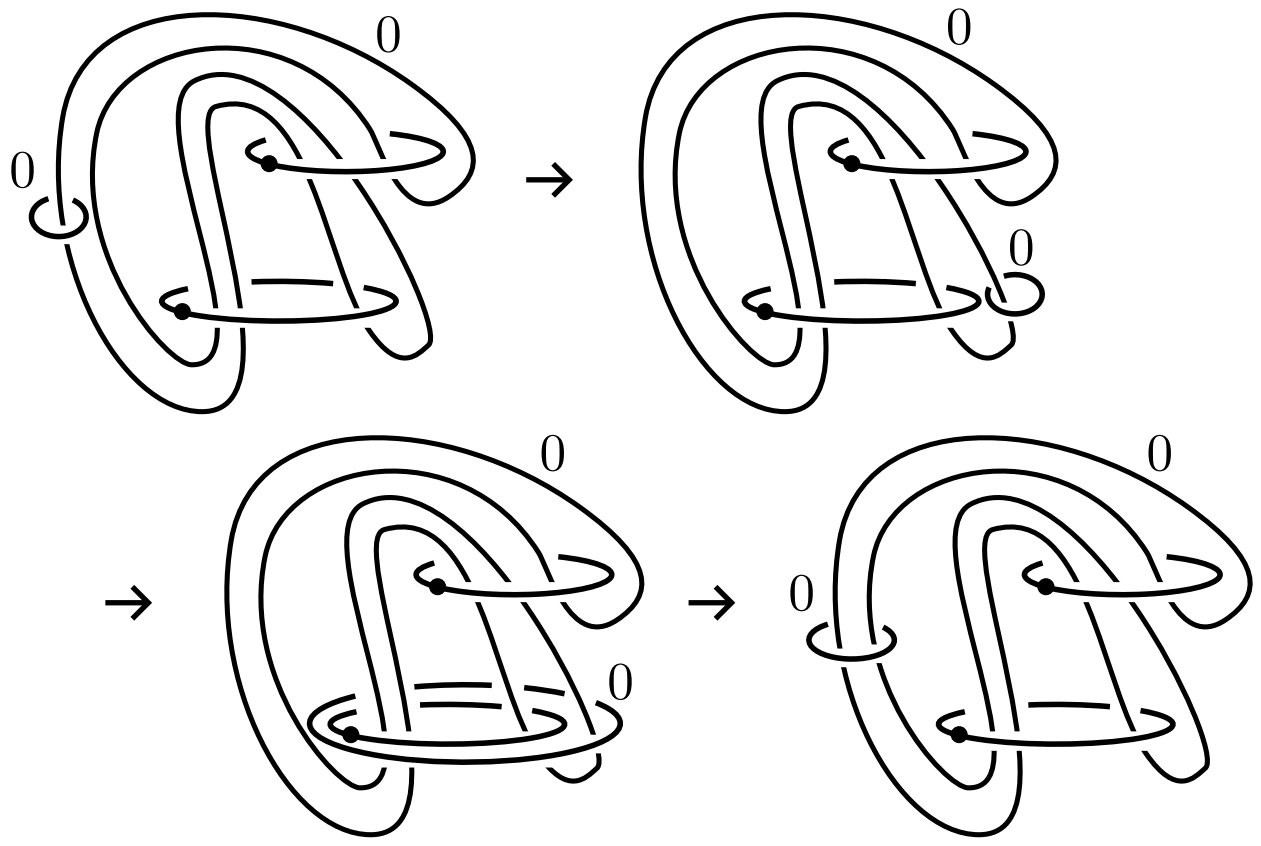
    \caption{A sequence of isotopies from our diagram of the exterior of the spun trefoil to one found in the literature. There is a $3$-handle not drawn.}
    \label{fig:example5}
\end{figure}

The Kirby diagram of the exterior of the spun trefoil obtained using our algorithms appears to differ from the diagrams in the literature (cf.~\cite{GS_book, pricetwist}), which are constructed by doubling a Kirby diagram of the exterior of a ribbon disk whose boundary is the connected sum of the trefoil and its mirror image. Nevertheless, Figure~\ref{fig:example5} shows a sequence of isotopies relating both diagrams.

\subsubsection*{Kirby diagrams of the exteriors of twist roll spun trefoils}
\begin{figure}[htbp]
    \begin{subfigure}{\textwidth}
        \centering
        \def\svgwidth{0.75\columnwidth}
\begingroup%
  \makeatletter%
  \providecommand\color[2][]{%
    \errmessage{(Inkscape) Color is used for the text in Inkscape, but the package 'color.sty' is not loaded}%
    \renewcommand\color[2][]{}%
  }%
  \providecommand\transparent[1]{%
    \errmessage{(Inkscape) Transparency is used (non-zero) for the text in Inkscape, but the package 'transparent.sty' is not loaded}%
    \renewcommand\transparent[1]{}%
  }%
  \providecommand\rotatebox[2]{#2}%
  \newcommand*\fsize{\dimexpr\f@size pt\relax}%
  \newcommand*\lineheight[1]{\fontsize{\fsize}{#1\fsize}\selectfont}%
  \ifx\svgwidth\undefined%
    \setlength{\unitlength}{461.34018305bp}%
    \ifx\svgscale\undefined%
      \relax%
    \else%
      \setlength{\unitlength}{\unitlength * \real{\svgscale}}%
    \fi%
  \else%
    \setlength{\unitlength}{\svgwidth}%
  \fi%
  \global\let\svgwidth\undefined%
  \global\let\svgscale\undefined%
  \makeatother%
  \begin{picture}(1,0.42140462)%
    \lineheight{1}%
    \setlength\tabcolsep{0pt}%
    \put(0,0){\includegraphics[width=\unitlength,page=1]{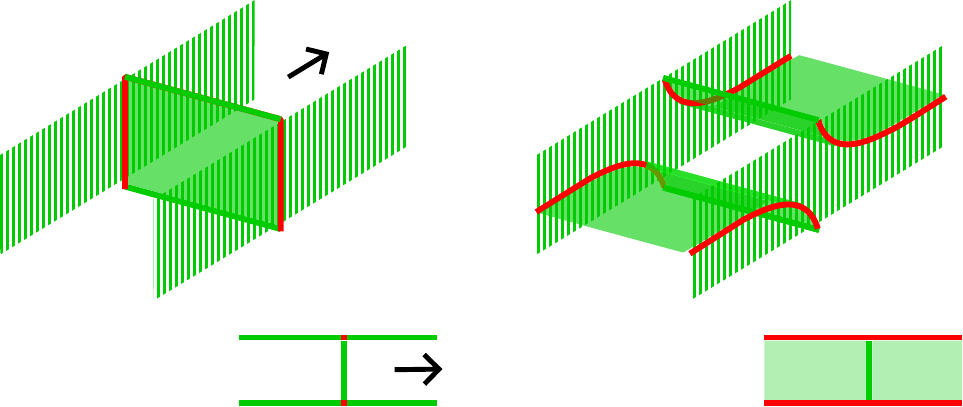}}%
    \put(0.83505419,0.02177175){\color[rgb]{0,0,0}\makebox(0,0)[t]{\lineheight{10}\smash{\begin{tabular}[t]{c}$1$\end{tabular}}}}%
    \put(0.96185696,0.02177175){\color[rgb]{0,0,0}\makebox(0,0)[t]{\lineheight{10}\smash{\begin{tabular}[t]{c}$1$\end{tabular}}}}%
  \end{picture}%
\endgroup%

               \vspace{1em}
        \subcaption{Twisting along the $\mu$-direction.}
    \end{subfigure}
    
    \vspace{1em}
    
    \begin{subfigure}{\textwidth}
        \centering
        
        \def\svgwidth{0.75\columnwidth}
\begingroup%
  \makeatletter%
  \providecommand\color[2][]{%
    \errmessage{(Inkscape) Color is used for the text in Inkscape, but the package 'color.sty' is not loaded}%
    \renewcommand\color[2][]{}%
  }%
  \providecommand\transparent[1]{%
    \errmessage{(Inkscape) Transparency is used (non-zero) for the text in Inkscape, but the package 'transparent.sty' is not loaded}%
    \renewcommand\transparent[1]{}%
  }%
  \providecommand\rotatebox[2]{#2}%
  \newcommand*\fsize{\dimexpr\f@size pt\relax}%
  \newcommand*\lineheight[1]{\fontsize{\fsize}{#1\fsize}\selectfont}%
  \ifx\svgwidth\undefined%
    \setlength{\unitlength}{525.97179984bp}%
    \ifx\svgscale\undefined%
      \relax%
    \else%
      \setlength{\unitlength}{\unitlength * \real{\svgscale}}%
    \fi%
  \else%
    \setlength{\unitlength}{\svgwidth}%
  \fi%
  \global\let\svgwidth\undefined%
  \global\let\svgscale\undefined%
  \makeatother%
  \begin{picture}(1,0.35008784)%
    \lineheight{1}%
    \setlength\tabcolsep{0pt}%
    \put(0,0){\includegraphics[width=\unitlength,page=1]{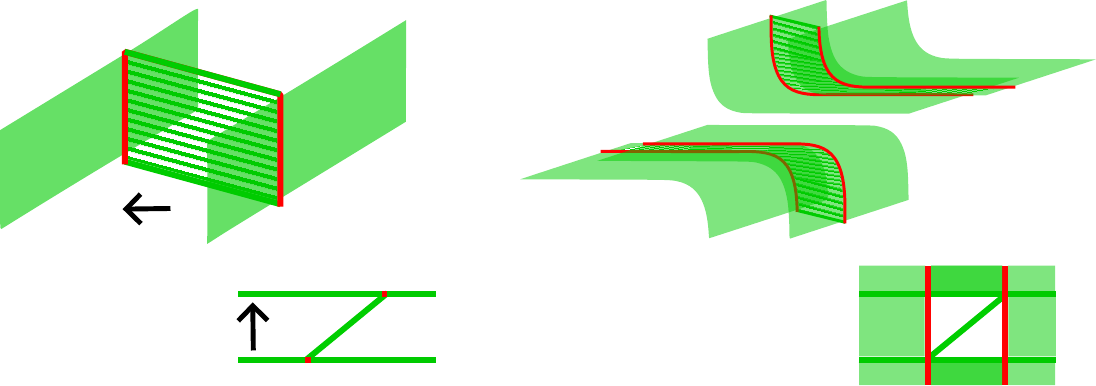}}%
    \put(0.94061211,0.03909617){\color[rgb]{0,0,0}\makebox(0,0)[t]{\lineheight{10}\smash{\begin{tabular}[t]{c}$2$\end{tabular}}}}%
    \put(0.81227944,0.03909617){\color[rgb]{0,0,0}\makebox(0,0)[t]{\lineheight{10}\smash{\begin{tabular}[t]{c}$2$\end{tabular}}}}%
    \put(0,0){\includegraphics[width=\unitlength,page=2]{roll_spun_local.pdf}}%
    \put(0.88357536,0.03909617){\color[rgb]{0,0,0}\makebox(0,0)[t]{\lineheight{10}\smash{\begin{tabular}[t]{c}$3$\end{tabular}}}}%
  \end{picture}%
\endgroup%

            \vspace{0.5em}
        \subcaption{Twisting along the $\lambda$-direction.}
    \end{subfigure}
    \caption{}
    \label{fig:twist_roll_local}
\end{figure}

\begin{figure}
    \centering
    \def\svgwidth{0.95\columnwidth}
    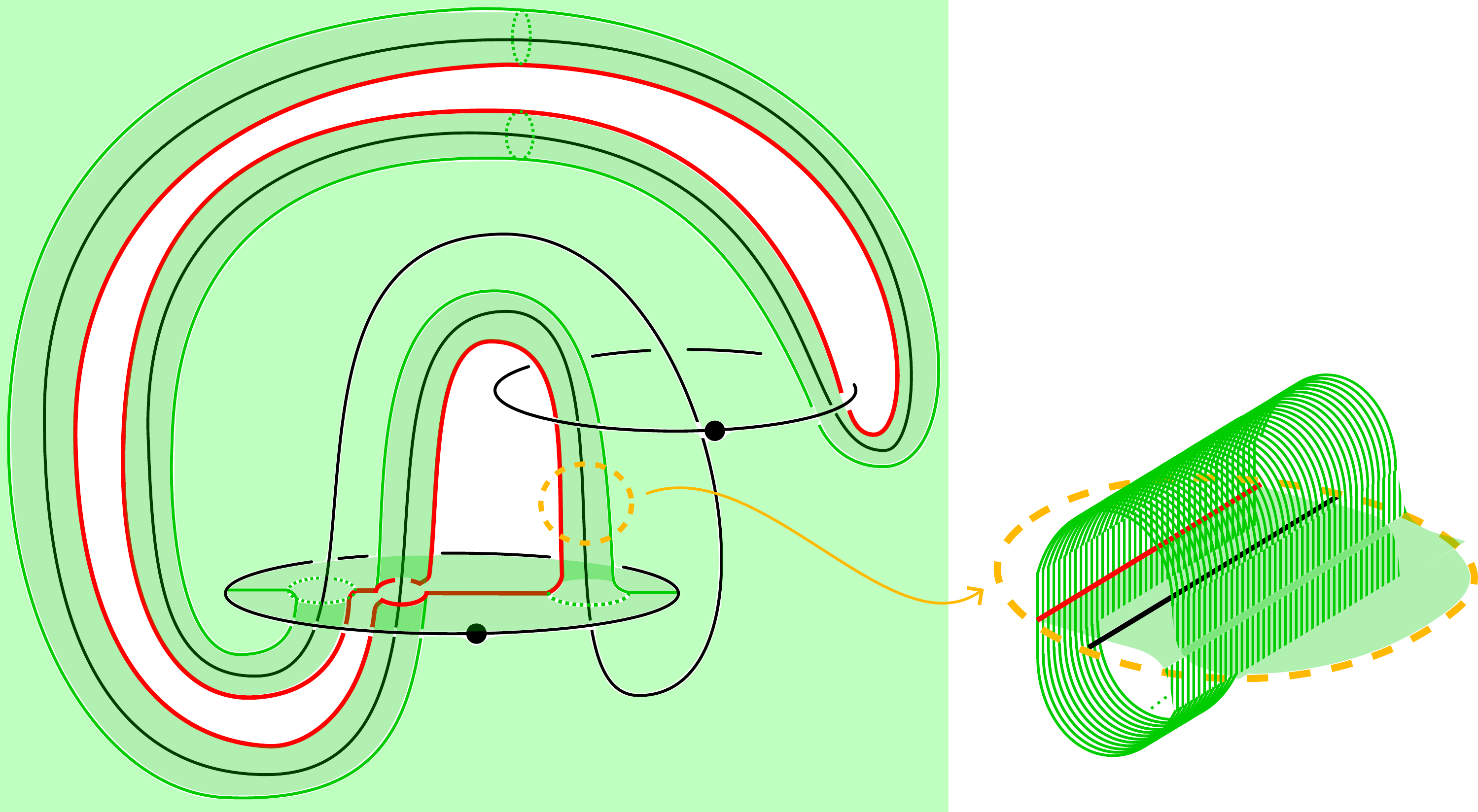
    \caption{Exterior of the $1$-twist spun trefoil.}
    \label{fig:twist}
\end{figure}

We proceed from the final picture in Figure~\ref{fig:example2} to obtain a Kirby diagram using Algorithm~\ref{alg:nicemu} and Remark~\ref{rmk:dotted} (\ref{stp:dottedsecond}). More precisely, using dotted circle notation~\cite[Figure~5.33]{GS_book}, we replace each $\beta$-curve with a dotted circle orthogonal to the blackboard and keep the $\alpha$-curve as attaching circle of a $4$-dimensional $2$-handle with blackboard framing. Then add a dual $2$-handle with attaching circle given by a meridian altered appropriately by the monodromy. The resulting Kirby diagrams are shown in Figures~\ref{fig:twist} and~\ref{fig:roll2}. The attaching sphere of the $3$-handle is drawn in green. Different shades of green reflect the number of layers that appear, where darker regions contain more layers. Figure~\ref{fig:twist_roll_local} shows the attaching circle of a $2$-handle and attaching sphere of a $3$-handle in a neighborhood of the blackboard, where the monodromy is supported. We obtain the initial picture on the left-hand sides by enlarging Figure~\ref{fig:spun_trefoil_3_handle} near the red meridian. The twist directions are indicated by an arrow. The results of the monodromy after $1$-twist and $1$-roll are shown on the right-hand sides of Figure~\ref{fig:twist_roll_local}, respectively. The lower halves of the figures contain a projection of the attaching spheres on the blackboard with the number of sheets in the preimage indicated.

\begin{figure}[htbp]
    \centering
    \def\svgwidth{0.95\columnwidth}
    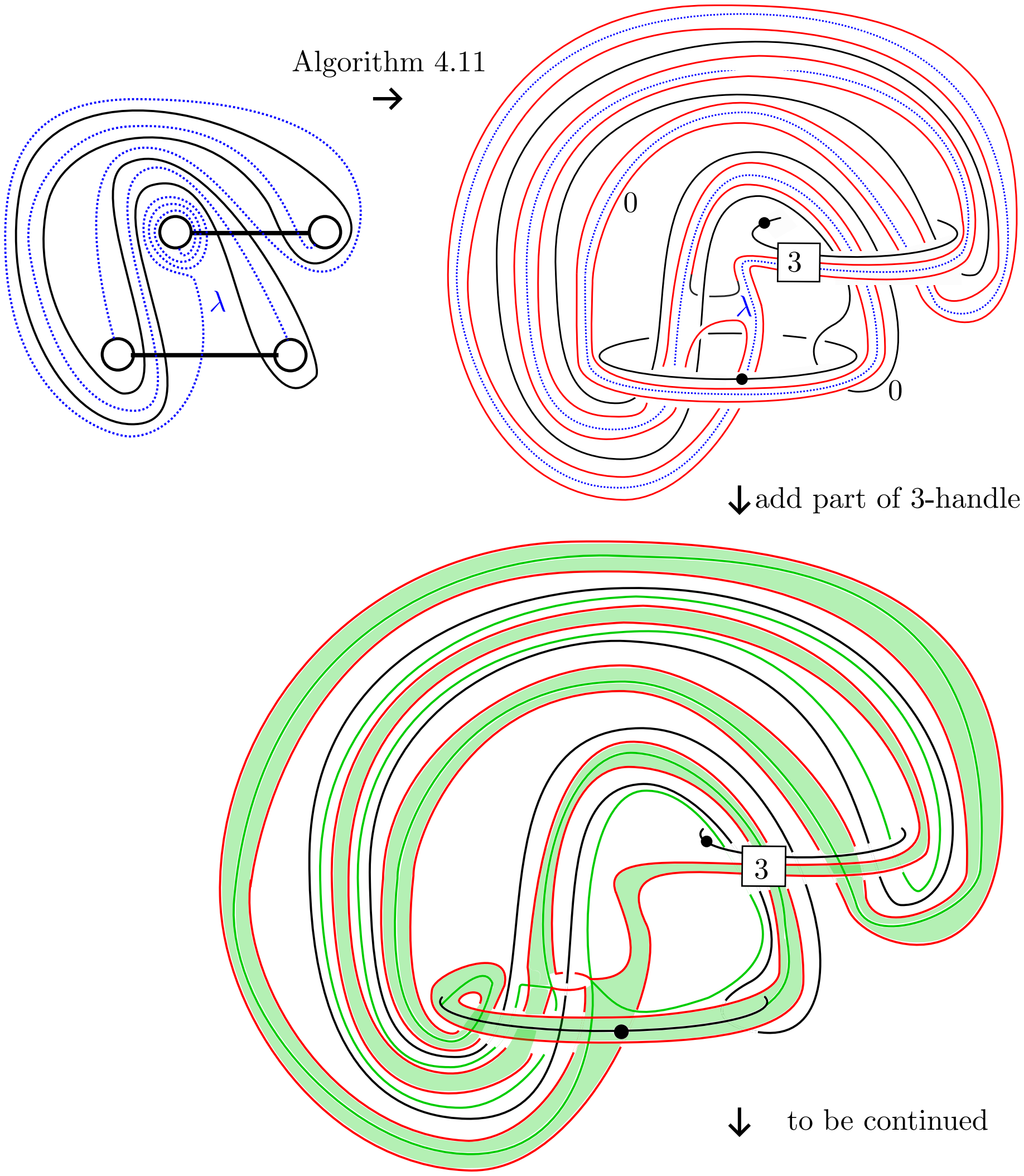
    \caption{Exterior of the $1$-roll spun trefoil. The altered meridian in red is obtained by performing a Dehn twist along $\lambda$. Only a region near the blackboard is shown, the attaching sphere of the $3$-handle is to be completed in the next figure. The box indicates a full twist of all three strands.}
    \label{fig:roll}
\end{figure}

\begin{figure}[htbp]
    \centering
    \def\svgwidth{0.7\columnwidth}
\begingroup%
  \makeatletter%
  \providecommand\color[2][]{%
    \errmessage{(Inkscape) Color is used for the text in Inkscape, but the package 'color.sty' is not loaded}%
    \renewcommand\color[2][]{}%
  }%
  \providecommand\transparent[1]{%
    \errmessage{(Inkscape) Transparency is used (non-zero) for the text in Inkscape, but the package 'transparent.sty' is not loaded}%
    \renewcommand\transparent[1]{}%
  }%
  \providecommand\rotatebox[2]{#2}%
  \newcommand*\fsize{\dimexpr\f@size pt\relax}%
  \newcommand*\lineheight[1]{\fontsize{\fsize}{#1\fsize}\selectfont}%
  \ifx\svgwidth\undefined%
    \setlength{\unitlength}{1376.50594396bp}%
    \ifx\svgscale\undefined%
      \relax%
    \else%
      \setlength{\unitlength}{\unitlength * \real{\svgscale}}%
    \fi%
  \else%
    \setlength{\unitlength}{\svgwidth}%
  \fi%
  \global\let\svgwidth\undefined%
  \global\let\svgscale\undefined%
  \makeatother%
  \begin{picture}(1,0.82406372)%
    \lineheight{1}%
    \setlength\tabcolsep{0pt}%
    \put(0,0){\includegraphics[width=\unitlength,page=1]{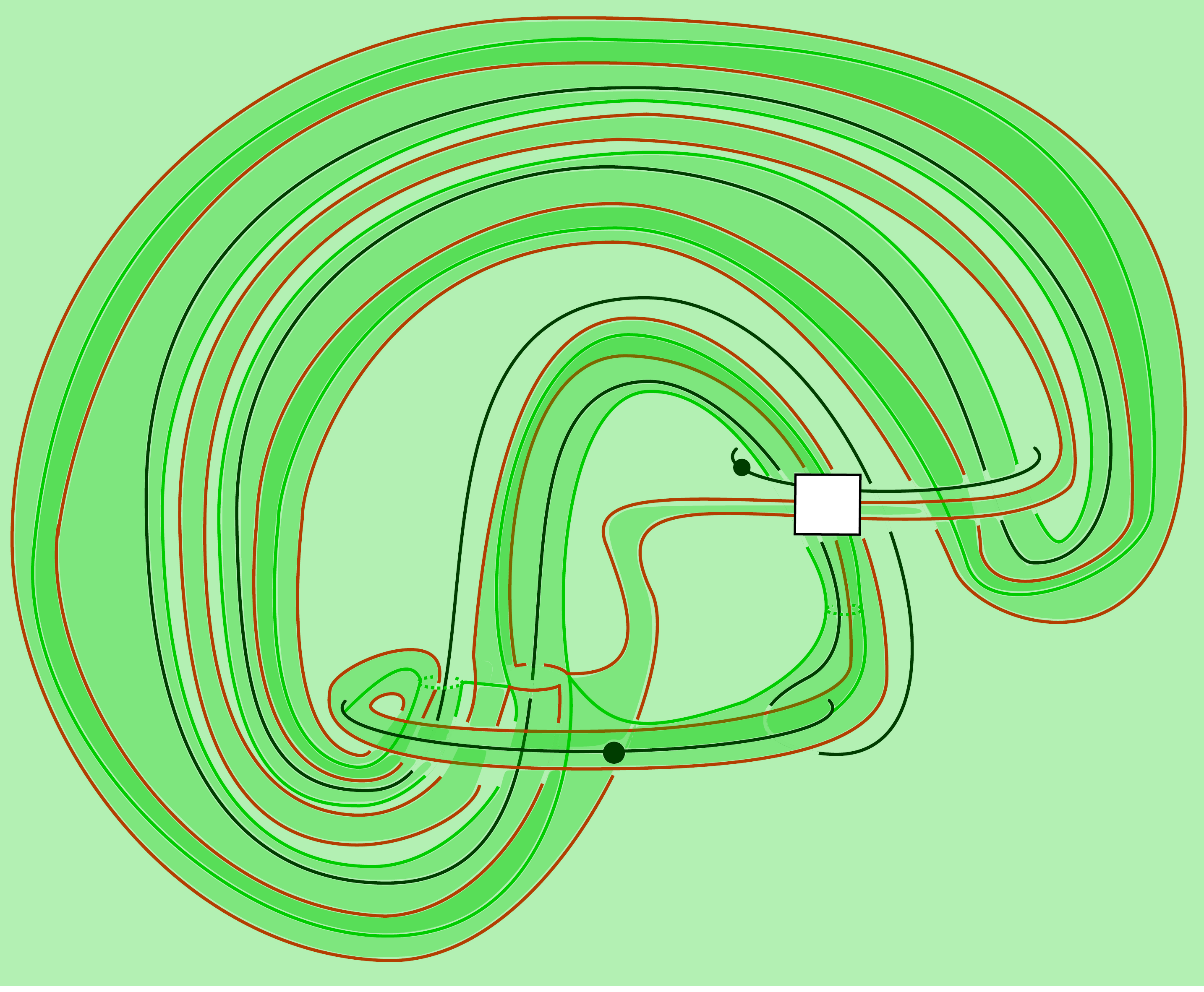}}%
    \put(0.67522305,0.38939446){\color[rgb]{0,0,0}\rotatebox{0.31834045}{\makebox(0,0)[lt]{\lineheight{1.25}\smash{\begin{tabular}[t]{l}$3$\end{tabular}}}}}%
    \put(0,0){\includegraphics[width=\unitlength,page=2]{1_roll_w_3_handle_part2.pdf}}%
    \put(0.82466667,0.06356612){\color[rgb]{0,0,0}\makebox(0,0)[t]{\lineheight{10}\smash{\begin{tabular}[t]{c}$2$\end{tabular}}}}%
    \put(0.69505065,0.09144796){\color[rgb]{0,0,0}\makebox(0,0)[t]{\lineheight{10}\smash{\begin{tabular}[t]{c}$5$\end{tabular}}}}%
    \put(0.75187721,0.05143115){\color[rgb]{0,0,0}\makebox(0,0)[t]{\lineheight{10}\smash{\begin{tabular}[t]{c}$3$\end{tabular}}}}%
    \put(0.62819446,0.06341802){\color[rgb]{0,0,0}\makebox(0,0)[t]{\lineheight{10}\smash{\begin{tabular}[t]{c}$4$\end{tabular}}}}%
  \end{picture}%
\endgroup%

    \caption{Exterior of the $1$-roll spun trefoil. The numbers indicate the numbers of layers of the $3$-handle attaching sphere above and below the orange elliptical region. All $2$-handles are $0$-framed.}
    \label{fig:roll2}
\end{figure}

\begin{figure}[htbp]
    \centering
    \begin{subfigure}[b]{0.9\textwidth}
        \centering
        \def\svgwidth{0.95\columnwidth}
         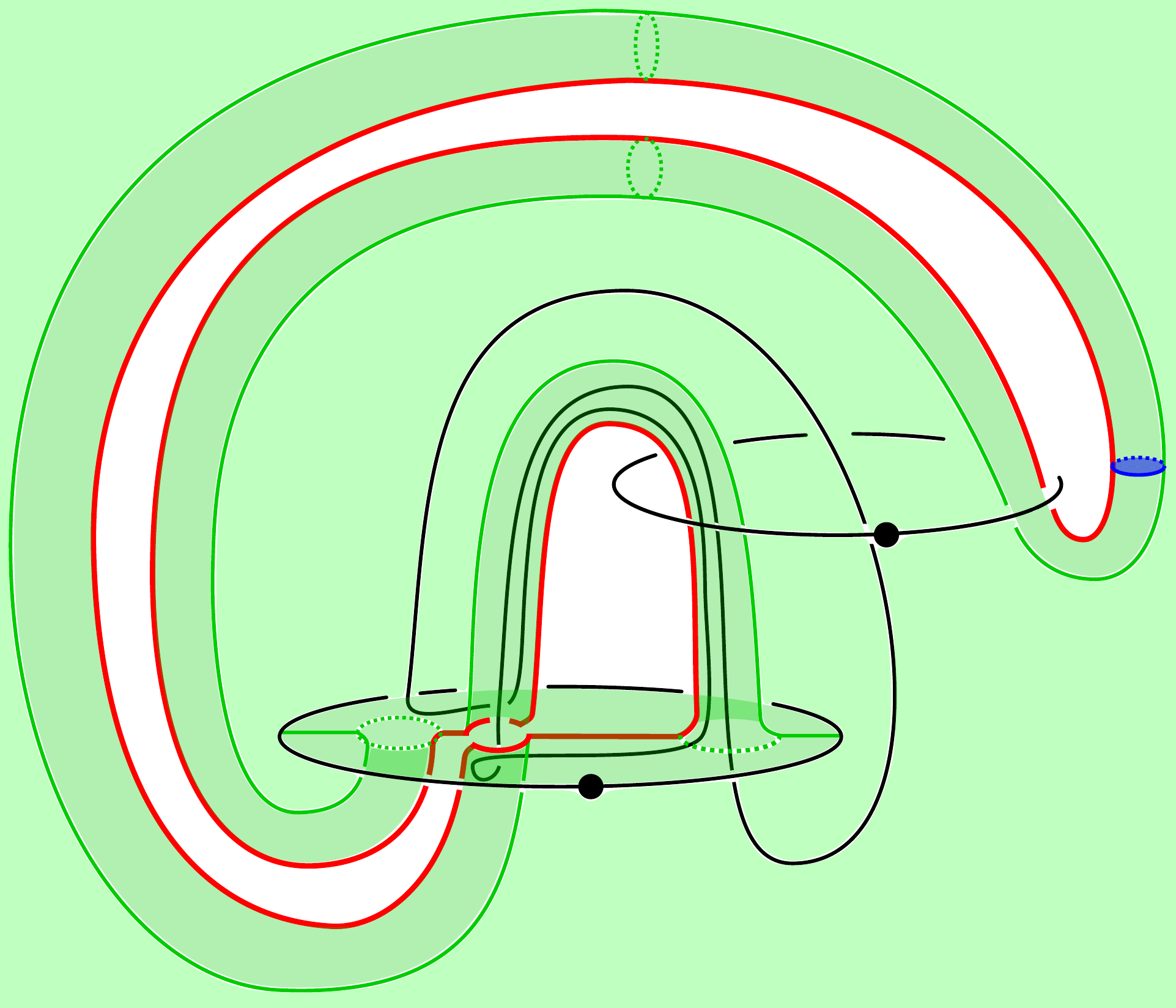
        \caption{Handleslide.}
        \label{fig:first}
    \end{subfigure}
    \\[.5cm]
    \begin{subfigure}[b]{0.9\textwidth}
        \centering
        \def\svgwidth{0.95\columnwidth}
         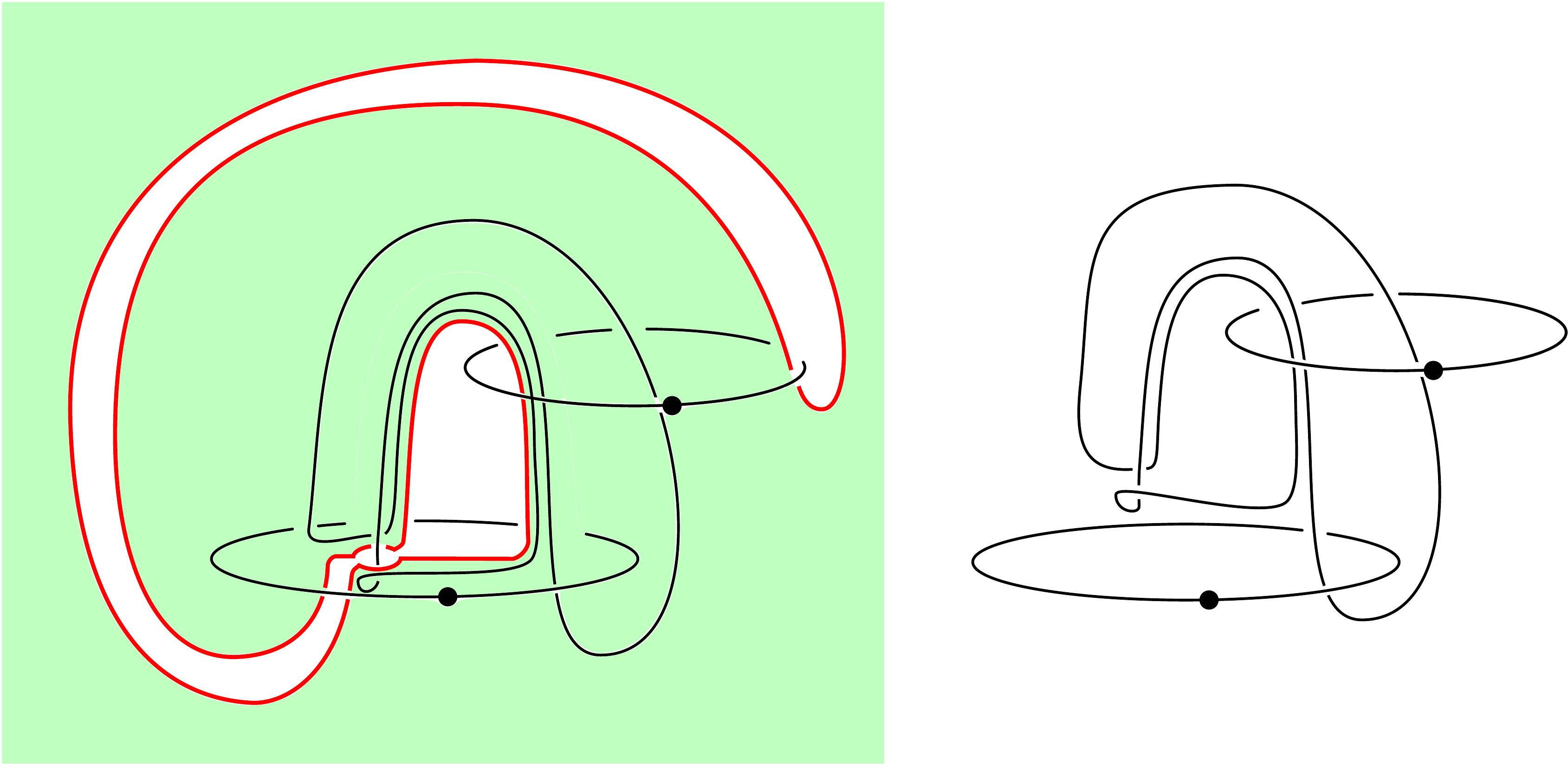
        \caption{Handle cancellation.}
        \label{fig:second}
    \end{subfigure}
    \caption{Kirby moves to simplify the 1-twist spun trefoil knot exterior. (A) The result of sliding the black $2$-handle over the red $2$-handle in Figure~\ref{fig:twist}. The blue disk indicates the possibility to slide the $3$-handle over the red $2$-handle. (B) Canceling the $3$-handle with the red $2$-handle. In the final picture, there is an obvious cancellation of the remaining $2$-handle with the lower dotted circle.} 
    \label{fig:Kirby_absolut}
\end{figure}

\begin{figure}[htbp]
   \centering
   \def\svgwidth{0.95\columnwidth}
        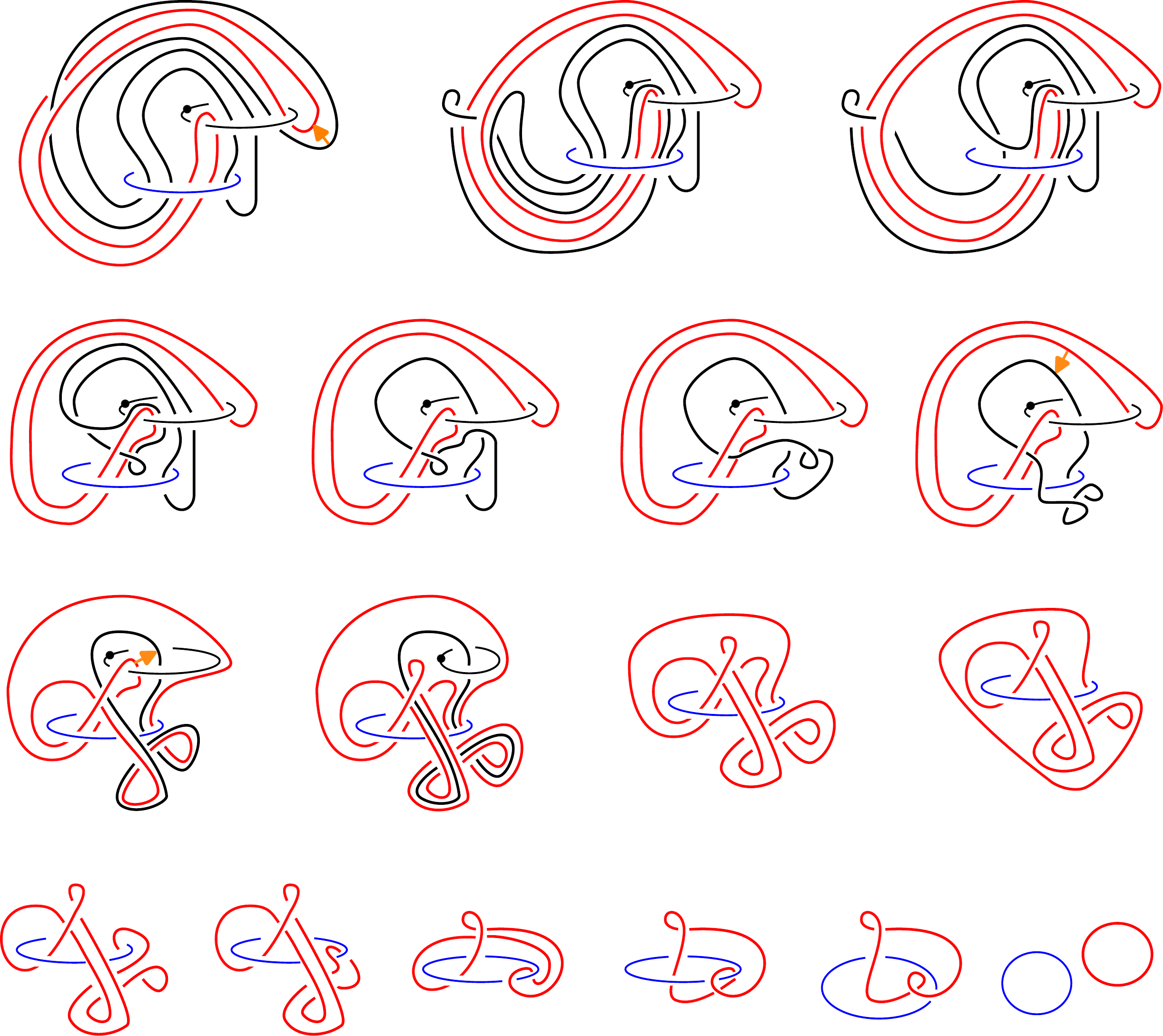
   \caption{A sequence of isotopies, handle slides (indicated by small arrows) and handle cancellations starting from the relative Kirby diagram of the exterior of the $1$-twist spun trefoil. The blue unknot denotes the surgery unknot. The framings of all $2$-handles are given by blackboard framing. In the final picture, the $2$-handle with red attaching circle is canceled with one of the $3$-handles not drawn. The remaining diagram is precisely the diagram for the standard relative decomposition of $(D^3 \times S^1,S^2 \times S^1)$, which is the complement of the unknot.}
   \label{fig:Kirby_relative}
\end{figure}

The seminal work by Zeeman~\cite{Zeeman} implies that every $\pm1$-twist spun knot is isotopic to the unknot in $S^4$, independent of the underlying knot in $S^3$. Using Kirby calculus~\cite{kirby_calculus}, we provide two alternative proofs that the exterior of the $1$-twist spun trefoil is diffeomorphic to $S^1\times D^3$, one using the non-relative diagram (see Figure~\ref{fig:Kirby_absolut}) and one using the relative diagram (see Figure~\ref{fig:Kirby_relative}).

\let\MRhref\undefined
\bibliographystyle{hamsalpha}  
\bibliography{Sources}  

\end{document}